\documentclass[11pt]{amsart}

\usepackage[T1]{fontenc}
\usepackage[utf8]{inputenc}
\usepackage{lmodern}
\usepackage[margin=1in]{geometry}
\usepackage{amsmath,amssymb,mathtools,amsthm}
\usepackage{mathrsfs}
\usepackage{booktabs,array,longtable}
\usepackage{enumitem,needspace}
\usepackage{microtype}
\DeclareMathSizes{9.3}{9.3}{7}{5}
\usepackage{xcolor}
\usepackage[colorlinks=true,linkcolor=blue!50!black,citecolor=blue!50!black,urlcolor=blue!50!black]{hyperref}
\numberwithin{equation}{section}
\newtheorem{theorem}{Theorem}[section]
\newtheorem{proposition}[theorem]{Proposition}
\newtheorem{lemma}[theorem]{Lemma}
\newtheorem{corollary}[theorem]{Corollary}
\theoremstyle{definition}

\theoremstyle{remark}
\newtheorem{remark}[theorem]{Remark}
\newcommand{\C}{\mathbb C}
\newcommand{\R}{\mathbb R}
\newcommand{\Q}{\mathbb Q}
\newcommand{\Z}{\mathbb Z}
\newcommand{\N}{\mathbb N}
\newcommand{\HH}{\mathfrak H}
\newcommand{\one}{\mathbf1}
\DeclareMathOperator{\Tr}{Tr}
\DeclareMathOperator{\Com}{Com}
\DeclareMathOperator{\Span}{span}
\DeclareMathOperator{\Sym}{Sym}
\DeclareMathOperator{\gr}{gr}
\DeclareMathOperator{\diag}{diag}
\DeclareMathOperator{\wt}{wt}
\DeclareMathOperator{\id}{id}
\DeclareMathOperator{\rank}{rank}

\DeclareMathOperator{\Vir}{Vir}

\newcommand{\ip}[2]{\langle #1,#2\rangle}
\newcommand{\norm}[1]{\lVert #1\rVert}
\setlist[enumerate]{label=\textup{(\roman*)},leftmargin=2.1em}
\setlist[itemize]{leftmargin=1.8em}
\allowdisplaybreaks[2]
\hypersetup{pdftitle={Generalized parafermion and modularity of Nahm sums},pdfauthor={Kaiwen Sun and Haowu Wang}}

\title{Generalized parafermion and modularity of Nahm sums}
\author{Kaiwen Sun}
\address{School of Mathematical Sciences, University of Science and Technology of China, Hefei 230026, Anhui, China}
\email{kwsun@ustc.edu.cn}
\author{Haowu Wang}
\address{School of Mathematics and Statistics, Wuhan University, Wuhan 430072, Hubei, China}
\email{haowu.wangmath@whu.edu.cn}

\subjclass[2020]{Primary 11F03, 17B69; Secondary 11P84, 17B67}
\keywords{Vertex operator algebras, parafermion, Dynkin diagrams, twisted modules, modularity}

\begin{document}

\begin{abstract}
We introduce the Nahm vertex operator algebra associated with an ordered pair of simply-laced simple Lie algebras as a generalization of parafermions. We show that the Nahm VOA associated with the pair $(\mathfrak g,\mathfrak{sl}_n)$ gives the parafermion VOA $K(\mathfrak g,n)$. We prove that all Nahm VOAs are unitary and strongly rational. As an application, we prove the modularity conjecture for generalized Nahm sums attached to all ordered pairs of Dynkin diagrams including tadpoles.
\end{abstract}

\maketitle

\section{Introduction}\label{sec:introduction}

Let $q=e^{2\pi i\tau}$ with $\tau\in\HH$, and write
$$
 (a;q)_n=\prod_{j=0}^{n-1}(1-aq^j),\qquad n\in\Z_{\geq0}.
$$
For a rational matrix $A$, a vector $B$, a scalar $C$ and a positive integral diagonal matrix $D=\operatorname{diag}(d_1,\ldots,d_r)$ such that $AD$ is symmetric positive definite, the generalized Nahm sum is
\begin{equation}\label{eq:intro-nahm-sum}
 \mathcal F_{A,B,C,D}(\tau):=
 \sum_{\mathbf n\in\N^r}
 \frac{q^{\frac12\mathbf n^tAD\mathbf n+\mathbf n^tB+C}}
 {\prod_{j=1}^r(q^{d_j};q^{d_j})_{n_j}}.
\end{equation}
Here $\N=\Z_{\geq0}$.  When $D=I_r$, this is the original Nahm sum studied in connection with 2d CFT characters and the dilogarithm function \cite{Nahm2007,Zagier2007}. Mizuno introduced the generalization to symmetrizable matrices \cite{Mizuno2025}. We use the notation from our previous work \cite[(1.4)]{SunWang2026}.

In this paper, we realize the generalized Nahm sums for Dynkin pairs as traces on modules of a vertex operator algebra (VOA) associated with an ordered pair of simply laced root systems. Diagram automorphisms of the two root systems account for the two symmetrizers in the sum.

\subsection{Dynkin data}

We call the Dynkin diagrams of types $A,B,C,D,E,F,G$ ordinary Dynkin diagrams and additionally allow the tadpole diagrams $T_r$. 
For an ordinary Dynkin diagram $X$, let $r_X$ and $h_X$ be its rank and Coxeter number, let $C_X$ be its Cartan matrix, and let $D_X$ be its diagonal symmetrizer. Then
$$
 (C_X)_{ij}=\frac{2\langle\alpha_i,\alpha_j\rangle}
 {\langle\alpha_j,\alpha_j\rangle},\qquad
 D_X=\operatorname{diag}(d_i(X)),\qquad C_XD_X=(C_XD_X)^t.
$$
For an ordered pair $(X,Y)$ of Dynkin diagrams in \eqref{eq:intro-diagram-table},
we use the data of \cite[Conjecture~1.1]{SunWang2026},
\begin{align}
 A(X,Y)&=C_X\otimes C_Y^{-1},
 \label{eq:intro-pair-matrices}\\
 C(X,Y)&=-\frac{h_X\operatorname{Tr}(D_X)\operatorname{Tr}(D_Y)}
 {24(h_X+h_Y)},\label{eq:intro-pair-constant}\\
 D(X,Y)&=D_X\otimes D_Y.
\end{align}
We write $F_{X,Y}=\mathcal F_{A(X,Y),0,C(X,Y),D(X,Y)}$. The Dynkin diagrams used in this paper are
\begin{equation}\label{eq:intro-diagram-table}
\begin{array}{c|c|c}
 X&h_X&D_X\\ \hline
 A_r&r+1&I_r\\
 B_r&2r&\operatorname{diag}(2,\ldots,2,1)\\
 C_r&2r&\operatorname{diag}(1,\ldots,1,2)\\
 D_r&2r-2&I_r\\
 E_6,E_7,E_8&12,18,30&I_{r_X}\\
 F_4&12&\operatorname{diag}(2,2,1,1)\\
 G_2&6&\operatorname{diag}(1,3)\\
 T_r&2r+1&I_r.
\end{array}
\end{equation}
Here $r\ge1$ for $A_r,T_r$, $r\ge2$ for $B_r,C_r$, and $r\ge4$ for $D_r$. For the tadpole $T_r$ we take $C_{T_r}$ to be $C_{A_r}$ with its last diagonal entry replaced by $1$ \cite[Section~1]{SunWang2026}.

For diagrams of type $A,D,E,T$, the conjectured modularity of $F_{X,Y}$ came from the fermionic character formulas.  Kedem, Klassen, McCoy and Melzer gave quasiparticle sums for diagonal affine coset characters \cite{KKMM1993a} and for Virasoro minimal-model characters \cite{KKMM1993b}.  Melzer studied supersymmetric analogues \cite{Melzer1994}, and Keegan and Nahm compared the parameters of Nahm sums with coset data \cite{KeeganNahm2011}.  In \cite{SunWang2026} we formulated the extension to $B,C,F,G$ using the two symmetrizers above. 
Using $Y$-system periodicity for pairs of Dynkin diagrams \cite{Keller2013}, Lee proved that every solution of the Nahm equations for an $A,D,E,T$ pair gives a torsion class in the Bloch group \cite{Lee2013}.
For general symmetric matrices, Calegari, Garoufalidis and Zagier proved that modularity implies torsion at the distinguished positive solution \cite{CGZ2023}.  Mizuno extended this implication to symmetrizable matrices \cite{Mizuno2025}.  The stronger condition of torsion at every solution fails for some modular sums \cite{VlasenkoZwegers2011} and can also hold for a matrix admitting no modular sum \cite{Guo2026}. Nahm sums have also arisen recently in three-dimensional
supersymmetric gauge theories \cite{FerrariGarnerKim2024,CreutzigGarnerKim2025,GangKimParkStubbs2025}.

\subsection{Main results}
Let $R,S$ be irreducible simply laced root systems. Write $Q_R,P_R$ for the root and weight lattices of $R$ and similarly for $S$.
Set $L=Q_R\otimes Q_S$, $\Lambda=Q_R\otimes P_S$ and $\mathcal D_0=\Lambda/L$. 
Let $\omega$ be the conformal vector of the lattice VOA $V_L$.
Write $\Phi_R^+$ for the positive roots of $R$ and $\Phi_S$ for
all roots of $S$. Denote
$$
 E=\sum_{\alpha\in\Phi_R^+}\sum_{\beta\in\Phi_S} e^{\alpha\otimes\beta},
 \qquad e=\frac{h_R\omega-E}{h_R+h_S},\qquad
 f=\frac{h_S\omega+E}{h_R+h_S}.
$$
We use the cocycle in \eqref{eq:main-cocycle} and the mode convention
$Y(f,z)=\sum_{j\in\Z}f_jz^{-j-1}$. The \emph{Nahm VOA} $U_{R,S}$
has conformal vector $e$.

\begin{theorem}
\label{thm:intro-nahm-regularity}
For every pair of irreducible simply laced root systems $(R,S)$, the Nahm VOA
$$
 U_{R,S}=\ker_{V_{Q_R\otimes Q_S}} f_1
$$
is unitary and strongly rational.  It has central charge
$$
 c(U_{R,S})=\frac{h_R r_R r_S}{h_R+h_S}.
$$
Every irreducible $U_{R,S}$-module other than the vacuum has strictly
positive lowest conformal weight.
\end{theorem}

The conformal vector of $U_{R,S}$ is a positive
linear combination of the conformal vectors of finitely many unitary full diagonal affine cosets. Arakawa, Creutzig and Linshaw identify these cosets with unitary minimal-series $W$-algebras \cite[Theorems~12.1 and~12.6]{ACL2019}. Their conformal vectors have self-adjoint zero modes for the inherited positive form, and their nonvacuum irreducible modules have strictly positive lowest weights.
The strong rationality criterion of Dong, Jiao and Xu \cite[Theorem~3.1]{DongJiaoXu2026} then gives regularity and the
assertion on lowest weights.

The following theorem proves the Dynkin-pair modularity conjecture stated in \cite[Conjecture~1.1]{SunWang2026}.

\begin{theorem}\label{thm:intro-main}
For every ordered pair $(X,Y)$ in \eqref{eq:intro-diagram-table}, the function $F_{X,Y}$ is holomorphic on $\HH$, meromorphic at every cusp, and invariant under a principal congruence subgroup of $\mathrm{SL}_2(\Z)$.
\end{theorem}

For $(X,Y)$ take the simply laced diagrams $R$ and $S$ that fold to $X$ and $Y^\vee$ respectively, with diagram automorphisms $\nu$ and $\sigma$ as in Table~\ref{tab:folds} and \eqref{eq:indexed-dual}.
Matching the parameters in Theorem~\ref{thm:trace-formula} with those of $F_{X,Y}$ gives \eqref{eq:all-parameter-match},
$$
 F_{X,Y}(\tau)=Z_{\nu,\sigma}(\lambda\tau)
$$
for a positive rational $\lambda$. In the trace \eqref{eq:trace-modules} on a twisted $U_{R,S}$-module, $\nu$ determines the twist and $\sigma$ the insertion. For an ADE pair both automorphisms are trivial and $\lambda=1$. The trace is then the sum of the characters of the $U_{R,S}$-modules $H_a=\ker_{V_{L+a}}f_1$ over $a\in\mathcal D_0$
by Corollary~\ref{cor:ade}.

Several families already have explicit character or product formulas.
For an ordinary Dynkin diagram $Y$, the series $q^{-C(A_r,Y)}F_{A_r,Y}$ occurs in Cherednik and Feigin's Rogers--Ramanujan type identities by taking $p=r+1$, $c=0$ and allowing all weight-lattice cosets in \cite[Corollary~1.3]{CherednikFeigin2013}.  For $(A_r,T_k)$ with even $r$, modularity follows from the principal-subspace formulas of Bringmann, Calinescu, Folsom and Kimport \cite[Theorem~1.1]{BCFK2014}.  For odd $r$, Creutzig and Garner \cite{CreutzigGarner2026} proved the identity conjectured by Warnaar and Zudilin \cite{WarnaarZudilin2012}.
For the series $F_{T_r,T_1}$, the modularity was proved for $r=2$ \cite{CalinescuMilasPenn2016}, $r=3$ \cite{MilasWang2024}, and $r=4,5$
\cite{ShiWang2025}, then for all ranks \cite{ChernTranWakhare2026}. 
For the $(T_1,D_r)$ case, see \cite[(1.12)]{SunWang2026} and Wang--Wang \cite{WangWang2026}.  The modulo-nine Kanade--Russell identity gives $(T_1,G_2)$ \cite{Mizuno2026,Xia2026}, and its dual gives $(G_2,T_1)$ \cite{Xia2026}.  Further special cases are collected in \cite[Section~2]{SunWang2026}.

\subsection{The trace construction}

The quasiparticle interpretation of fermionic characters goes back \cite{KKMM1993a}. Kuniba, Nakanishi and Suzuki proposed such formulas for parafermions via the thermodynamic Bethe ansatz \cite{KNS1993}. In our construction the numerator records the energy of a lattice momentum and the denominator counts oscillator excitations at that momentum. The main problem is to show that the local bounds on those excitations can all be reached at once.

Section~\ref{sec:voa} proves Theorem~\ref{thm:intro-nahm-regularity} and constructs an auxiliary lattice $J$ and an extension $\widetilde U$ of $U_{R,S}\otimes V_J$ containing the fields that change charge.
Section~\ref{sec:modules} uses twisted lattice modules  \cite{BakalovKac2004} and a diagonal affine Casimir calculation to identify the lowest eigenspace of the local coset energy for each
root line of the second factor $S$. In Section~\ref{sec:trace} we compute the leading momentum components of these eigenspaces using simple-root currents of both signs. A height on the column weights and the affine PRV theorem \cite{PRV1967,Mathieu1989} give the charged states needed to reach all the bounds simultaneously. Taking the trace gives Theorem~\ref{thm:trace-formula}. Section~\ref{sec:modularity} matches
the orbit data with the matrices of $(X,Y)$ and proves
Theorem~\ref{thm:intro-main} by passing to a fixed-point algebra.

The $\mathbb Z_n$ parafermion currents of Zamolodchikov--Fateev \cite{ZamolodchikovFateev1985} have higher-rank analogues associated with affine Lie algebras \cite{Gepner1987}. For type $A$, Lam \cite{Lam2014LevelRank} established a level-rank duality for parafermion VOAs in tensor lattice VOAs, and Jiang--Lin \cite{JiangLin2022} realized parafermion VOAs as diagonal affine cosets. 
Section~\ref{sec:ade-a-parafermion} treats the family $(X,A_{n-1})$ with $X$ simply laced and $n\ge2$. Theorem~\ref{thm:ade-a-parafermion} identifies $U_{X,A_{n-1}}$ with $K(\mathfrak g_X,n)$ and its charge sectors with the corresponding parafermion modules. Corollary~\ref{cor:ade-a-extension} gives the locality condition for induction to $\widetilde U$ and counts its irreducible ordinary modules.

\begin{remark}
After completing this manuscript, we learned of two preprints on arXiv
\cite{Milas2026a,Milas2026b} that prove Theorem~\ref{thm:intro-main}
for $(X,Y)=(D_r,T_1)$ and $(E_n,T_1)$ with $n=6,7,8$.
\end{remark}

\section{The lattice construction and strong rationality}\label{sec:voa}

We construct the two commuting Virasoro vectors from diagonal affine cosets. Orthogonality between the row and column conformal vectors will give commutation, and the sum of the row conformal vectors will imply regularity.

\subsection{Conventions and a positivity lemma}

For a vertex operator algebra $A$ we write
$$
 Y(a,z)=\sum_{n\in\Z}a_nz^{-n-1},\qquad
 Y(\omega_A,z)=\sum_{n\in\Z}L_A(n)z^{-n-2}.
$$
Here $\one$ is the vacuum, $\omega_A$ is the conformal vector, and
$L_A(-1)$ is the translation operator.  A vertex subalgebra shares
the vacuum, vertex operators and translation. Its conformal vector may
differ from $\omega_A$. A conformal inclusion preserves $\omega_A$ as well.
A vertex algebra is of \emph{CFT type} if
$A=\bigoplus_{n\geq0}A_n$, $A_0=\C\one$, and every $A_n$ is finite
dimensional.  A state $a$ is quasiprimary if $L_A(1)a=0$.

For the grading conditions on modules we follow Dong, Li and Mason
\cite{DLM1997Regularity,DLM2000Trace}.  A weak module satisfies the module vertex-operator identities without
a grading requirement.  An ordinary module has a semisimple action of
$L_A(0)$, finite-dimensional eigenspaces, and weights bounded below in
each coset of $\Z$.  An admissible module has a nonnegative integer
grading compatible with the degree $\wt(a)-n-1$ of $a_n$. For an
automorphism of order $N$, twisted modes and admissible degrees lie in
$N^{-1}\Z$ and $N^{-1}\N$, respectively, with the same compatibility.
The vertex algebra is rational if admissible modules are completely reducible, and regular if every weak module is a direct sum of irreducible ordinary
modules.  We use
$$
 C_2(A)=\Span_{\C}\{a_{-2}b:a,b\in A\}.
$$
The condition $\dim A/C_2(A)<\infty$ is $C_2$-cofiniteness.  For
CFT-type vertex operator algebras, regularity is equivalent to
rationality and $C_2$-cofiniteness \cite[Theorem~4.5]{ABD2004}.
We call a vertex operator algebra \emph{strongly rational} if it is
simple, self-contragredient, rational, $C_2$-cofinite and of CFT type.
Self-contragredience means that the VOA is isomorphic to its
contragredient module. For a simple CFT-type VOA it is equivalent to the existence of a nondegenerate invariant bilinear form \cite{Li1994}.

Following \cite{DongLin2014}, we call $A$ \emph{unitary} if it has a positive definite Hermitian form $(\ ,\ )$, linear in the first variable, and an involutive antilinear automorphism $\phi$ fixing
$\one,\omega_A$, such that
\begin{equation}\label{eq:unitary-invariance}
 \bigl(Y(e^{zL_A(1)}(-z^{-2})^{L_A(0)}a,z^{-1})x,y\bigr)
       =\bigl(x,Y(\phi(a),z)y\bigr).
\end{equation}
The same identity defines a unitary ordinary module.  A real state means a state fixed by $\phi$.  For a real quasiprimary state $v$ of weight two, \eqref{eq:unitary-invariance} gives
\begin{equation}\label{eq:real-vir-adjoints}
 v_n^*=v_{2-n}.
\end{equation}
A Virasoro vector $v$ generates a vertex subalgebra $\Vir(v)$, with Virasoro operators $L^v(n)=v_{n+1}$.  Two Virasoro vectors commute if all the operators in their two Virasoro actions commute.  For a
vertex subalgebra $B\subset A$, we write
$$
 \Com_A(B)=\{x\in A:b_nx=0\text{ for all }b\in B,\ n\geq0\}.
$$

\begin{lemma}\label{lem:positive}
Let $M$ be a unitary module with finite-dimensional ambient conformal grades bounded below.  Let $v$ be a real quasiprimary Virasoro vector of ambient weight two acting with integral modes on $M$.  Then $v_1$
is nonnegative, and
\begin{equation}\label{eq:positive-kernel}
 \ker_M v_1=\ker_M v_0
 =\{x\in M:v_jx=0\text{ for every }j\geq0\}.
\end{equation}
\end{lemma}

\begin{proof}
The operator $v_1$ is Hermitian and preserves each ambient grade.
For an eigenvector $x$ with $v_1x=\lambda x$, let $k\geq0$ be maximal with $y=v_2^kx\ne0$. Such a $k$ exists because $v_2$ lowers ambient degree.  The Virasoro relations and \eqref{eq:real-vir-adjoints} give
$$
 v_2y=0,\qquad v_1y=(\lambda-k)y,\qquad
 \norm{v_0y}^2=2(\lambda-k)\norm{y}^2.
$$
Since $y\ne0$, this gives $\lambda\geq k\geq0$. If $v_1x=0$, the commutator $[v_1,v_j]=(1-j)v_j$ implies $v_jx=0$ for $j\geq2$.  Finally, 
\begin{equation}\label{eq:vir-zero-norm}
 \norm{v_0x}^2=\norm{v_2x}^2+2(v_1x,x)
\end{equation}
gives $v_0x=0$.  Conversely, $v_0x=0$ in this identity forces $(v_1x,x)=0$, and nonnegativity then gives $v_1x=0$.
\end{proof}

\subsection{An equivariant lattice extension}

Let $R,S$ be as in the introduction, with all roots of squared length two.
Fix simple roots $\alpha_i$ of $R$ and $\beta_a$ of $S$, with fundamental weights $\varpi_a$ of $S$ dual to the $\beta_a$.
Let $\nu,\sigma$ be based automorphisms of $R,S$, respectively.
Either may be the identity. Recall that
\begin{equation}\label{eq:first-lattices}
 L=Q_R\otimes Q_S,\qquad
 \Lambda=Q_R\otimes P_S\subset L^*.
\end{equation}
All tensor products of lattices carry the tensor product bilinear
form.  For an even integral lattice $P$, write $D_P=P^*/P$.
In the discriminant-form description of even overlattices \cite[Proposition~1.4.1]{Nikulin1980}, the glue for our extension is the graph in \eqref{eq:completion-graph}. We describe the construction
explicitly to exhibit both diagram actions.

Put $m_S=2\det C_S$, and let $J_S$ be a second copy of $Q_S$
with its form multiplied by $m_S-1$. Define
\begin{equation}\label{eq:graph-lattice}
 \begin{gathered}
 T=\{(\lambda,\mu)\in P_S\oplus P_S:\lambda-\mu\in Q_S\},\\
 \ip{(\lambda,\mu)}{(\lambda',\mu')}
     =\ip\lambda{\lambda'}+(m_S-1)\ip\mu{\mu'},\qquad
 K=Q_R\otimes T,\qquad J=Q_R\otimes J_S.
 \end{gathered}
\end{equation}
The first and auxiliary real spaces of $K$ are the orthogonal
spaces $L\otimes\R$ and $J\otimes\R$.

\begin{proposition}\label{prop:equivariant-completion}
The lattices $T,K,J$ are positive definite and even. The lattice
$T$ contains $Q_S\oplus J_S$, projects onto $P_S$ in the first
factor, and meets the two coordinate spaces in $Q_S$ and $J_S$.
The isometry $\sigma$ acts diagonally on $T$, and the actions of
$\nu\otimes\id$ and $\id\otimes\sigma$ on $K$ commute.
Moreover,
\begin{align}
 K\cap(L\otimes\R)&=L,&
 K\cap(J\otimes\R)&=J,&
 \operatorname{pr}_{L\otimes\R}K&=\Lambda,
 \label{eq:completion-projections}\\
 K/(L\oplus J)&\cong\Lambda/L
       \cong Q_R\otimes D_{Q_S}.\label{eq:completion-quotient}
\end{align}
There is an injective map
$\gamma_R:\Lambda/L\hookrightarrow D_J$ for which
\begin{equation}\label{eq:completion-graph}
 K=\bigcup_{a\in\Lambda/L}(L+a)\oplus(J+\gamma_R(a)).
\end{equation}
The auxiliary rank is $\rank J=r_Rr_S$.
\end{proposition}
\begin{proof}
Write $(\lambda,\mu)=(q+\mu,\mu)$ with $q\in Q_S$. Its norm squared is
$$
 \norm q^2+2\ip q\mu+m_S\norm\mu^2\in2\Z
$$
because $m_SC_S^{-1}=2\operatorname{adj}(C_S)$. Hence $T$ is even
and integral, and $m_S\ge2$ gives positivity. The same properties hold
for $J$ and $K$. The projection and intersection statements follow from
$\lambda-\mu\in Q_S$ in each simple-root coordinate of $Q_R$.
The auxiliary copy of an element of $\Lambda$ pairs integrally with $J$
and belongs to $J$ precisely when the original element lies in $L$.
Reduction modulo $J$ therefore defines the injection $\gamma_R$ and
gives \eqref{eq:completion-graph}. Both diagram actions preserve the
congruence and the form, and the rank is immediate.
\end{proof}

We use the canonical lifts
\begin{equation}\label{eq:fundamental-lifts}
 t_a=(\varpi_a,j_a)=(\varpi_a,\varpi_a)\in T,
 \qquad j_a\in J_S^*\qquad(1\leq a\leq r_S),
\end{equation}
where $j_a$ is the auxiliary copy of $\varpi_a$.
The vectors $t_a,(0,\beta_a)$ form an integral basis of $T$ permuted
by $\sigma$.

\subsection{The lattice vertex operator algebra and the local cosets}

Fix an integral matrix $\mathsf B_R$ satisfying
$\mathsf B_R+\mathsf B_R^t=C_R$.  For
$x=\sum_i\alpha_i\otimes x_i$ and
$y=\sum_i\alpha_i\otimes y_i$ in $K$, set
\begin{equation}\label{eq:main-cocycle}
 \epsilon(x,y)=
 (-1)^{\sum_{i,j}\mathsf B_{R,ij}\ip{x_i}{y_j}}.
\end{equation}
It is a bimultiplicative cocycle with
$$
 \epsilon(x,y)\epsilon(y,x)^{-1}=(-1)^{\ip{x}{y}},
 \qquad \epsilon(x,-x)=(-1)^{\ip{x}{x}/2}.
$$
For a sublattice $P\subset K$, write $\epsilon_P$ for its
restriction to $P\times P$.
For $P=L,J,K$, the lattice vertex operator algebra has the usual
Fock-space realization \cite{BakalovKac2004,Dong1993}
$$
 V_P=\Sym\bigl((P\otimes\C)\otimes t^{-1}\C[t^{-1}]\bigr)
       \otimes\C_\epsilon[P].
$$
The symmetric-algebra factor is the Heisenberg Fock space, and $\C_\epsilon[P]$ has basis $e^x$, with product
$e^xe^y=\epsilon(x,y)e^{x+y}$.  The Heisenberg modes satisfy
$[u(m),v(n)]=m\delta_{m+n,0}\ip{u}{v}$.  The lattice fields are
\begin{equation}\label{eq:ordinary-lattice-field}
 Y(e^x,z)=
 \exp\!\left(\sum_{n>0}\frac{x(-n)}n z^n\right)
 U_xz^{x(0)}
 \exp\!\left(-\sum_{n>0}\frac{x(n)}n z^{-n}\right),
 \qquad U_xe^y=\epsilon(x,y)e^{x+y}.
\end{equation}
If $\{u_j\}$ is an orthonormal basis of $P\otimes\R$, then $\omega_P=\frac12\sum_j u_j(-1)^2\one$, and its central charge
is $\rank P$.  A momentum vector $e^x$ has conformal weight $\ip{x}{x}/2$.

Write
$$
 V=V_L,\qquad \widetilde V=V_K,\qquad
 \omega=\omega_L,\qquad \omega_K=\omega+\omega_J.
$$
Positive definite even lattice vertex operator algebras are simple,
regular, and unitary \cite{DLM1997Regularity,DongLin2014}.  The
standard form makes the momentum vectors orthonormal and satisfies
$u(n)^*=u(-n)$ for real $u$.  The involution is
$\phi(u(-n)\one)=-u(-n)\one$ and $\phi(e^x)=e^{-x}$.  By Dong \cite{Dong1993}, the irreducible ordinary modules are $V_{P+a}$ for $a\in D_P$.  They are unitary \cite{DongLin2014}, with lowest weight $\min_{x\in P+a}\ip{x}{x}/2$.  In particular only $V_P$ has lowest weight zero.  On the first-factor modules
$V_{L+a}$, $a\in\Lambda/L$, the cocycle is fixed by
\begin{equation}\label{eq:ordinary-module-gauge}
 \epsilon(x,\lambda)=
 (-1)^{\sum_{i,j}\mathsf B_{R,ij}\ip{x_i}{\lambda_j}},
 \qquad x_i\in Q_S,\quad\lambda_j\in P_S.
\end{equation}
The exponent is integral, so \eqref{eq:ordinary-lattice-field}
also gives these module fields.

Let $\Phi_R^+,\Phi_S^+$ be the positive roots.  For a root $\alpha\in\Phi_R$ let $\omega_\alpha$ be the Heisenberg conformal vector on $\R\alpha\otimes(Q_S\otimes\R)$ and put
$E_\alpha=\sum_{\beta\in\Phi_S}e^{\alpha\otimes\beta}$.
Similarly, for $\beta\in\Phi_S$ let $\omega_\beta$ be the conformal vector on $(Q_R\otimes\R)\otimes\R\beta$ and put $E_\beta=\sum_{\alpha\in\Phi_R}e^{\alpha\otimes\beta}$.
These states depend only on the respective root lines.  Define
\begin{equation}\label{eq:total-exponential}
 E=\sum_{\alpha\in\Phi_R^+}E_\alpha
   =\sum_{\beta\in\Phi_S^+}E_\beta.
\end{equation}

For a simply laced root lattice $Q$ with simple Lie algebra $\mathfrak g$, write $L_{\mathfrak g}(k,0)$ for the simple affine VOA at level $k$. Using $V_Q=L_{\mathfrak g}(1,0)$ \cite{FrenkelKac1980}, form the diagonal affine coset
$$
 \mathcal C(Q)=\Com_{V_Q\otimes V_Q}\bigl(L_{\mathfrak g}(2,0)\bigr),
$$
where the diagonal currents generate the level-two subalgebra.

For each root line $\R\alpha$ of $R$, we call the copy of $\mathcal C(Q_S)$
in $V_{\Z\alpha\otimes Q_S}$ constructed below the \emph{row coset}
$\mathcal C_\alpha$. Similarly, the \emph{column coset} $\mathcal D_\beta$ is the copy of $\mathcal C(Q_R)$ in $V_{Q_R\otimes\Z\beta}$ associated with a root line $\R\beta$ of $S$. We call both families \emph{local cosets} in $V_L$ because each copy of the full diagonal affine coset uses only one root line in one of the two lattice factors. Each coset depends only on the line, independently of the sign of the root.

\begin{proposition}\label{prop:local-cosets}
There are simple regular unitary vertex subalgebras
$$
 \mathcal C_\alpha\subset V_{\Z\alpha\otimes Q_S},\qquad
 \mathcal D_\beta\subset V_{Q_R\otimes\Z\beta}
$$
with conformal vectors
\begin{equation}\label{eq:local-conformal-vectors}
 a_\alpha=\frac{2\omega_\alpha-E_\alpha}{h_S+2},\qquad
 b_\beta=\frac{2\omega_\beta+E_\beta}{h_R+2}.
\end{equation}
These local cosets satisfy $\mathcal C_\alpha\cong\mathcal C(Q_S)$
and $\mathcal D_\beta\cong\mathcal C(Q_R)$. Their conformal gradings
and translations on their own states are the ambient ones. Their conformal vectors are real and quasiprimary.
Every irreducible module for either local coset is unitary. Its lowest conformal weight is nonnegative and is zero only for the vacuum module.
\end{proposition}

\begin{proof}
Take $Q=Q_S$ or $Q_R$ and let $h$ be its Coxeter number, which equals the dual Coxeter number since $Q$ is simply laced.
The diagonal Cartan zero modes force a momentum $(p,q)$ to satisfy $p+q=0$.  The positive Cartan modes remove all diagonal oscillators. The joint kernel of the nonnegative diagonal Cartan modes is therefore the lattice vertex operator algebra for
\begin{equation}\label{eq:relative-lattice}
 Q_{\mathrm{rel}}=\{(p,-p):p\in Q\}\cong\sqrt2Q,
\end{equation}
and $\mathcal C(Q)$ is a subalgebra of the relative lattice algebra.

Fix an integral matrix $\mathsf B_Q$ with
$\mathsf B_Q+\mathsf B_Q^t=C_Q$, where $C_Q$ is the
Cartan matrix of $Q$, and use
$\epsilon_Q(p,q)=(-1)^{p^t\mathsf B_Qq}$ in simple-root
coordinates. For $Q_R$ take $\mathsf B_Q=\mathsf B_R$.
Then $\epsilon_Q(p,-p)=(-1)^{\ip{p}{p}/2}$.
The tensor-square cocycle restricts trivially to
$Q_{\mathrm{rel}}$. Write $\omega_1,\omega_2$ for
the two lattice conformal vectors and set
$$
 C_H=\sum_j u_j^{(1)}(-1)u_j^{(2)}(-1)\one,
 \quad R_{\mathrm{cross}}=-\sum_{\rho\in\Phi_Q}e^{(\rho,-\rho)},
 \quad \omega_{\mathrm{rel}}=\frac{\omega_1+\omega_2-C_H}{2},
$$
where $\{u_j\}$ is an orthonormal Cartan basis.  The Sugawara
conformal vector of the diagonal level-two algebra is \cite[Ch.~12]{Kac1990}
\begin{equation}\label{eq:relative-sugawara-state}
 \omega_{\mathrm{diag}}
 =\frac{(h+1)(\omega_1+\omega_2)+C_H+R_{\mathrm{cross}}}{h+2}.
\end{equation}
Indeed the within-factor quadratic Casimir sums are
$2(h+1)\omega_1$ and $2(h+1)\omega_2$.  The cross terms are
$2C_H+2R_{\mathrm{cross}}$. For the Lie algebra form
$\kappa$ defined by $x_1y=\kappa(x,y)\one$, the dual of $e^\rho$
is $-e^{-\rho}$ since $(e^\rho)_1e^{-\rho}=-\one$.  Division by $2(h+2)$ gives
\eqref{eq:relative-sugawara-state}.  The coset construction \cite{GKO1985}
therefore gives
\begin{equation}\label{eq:diagonal-relative-coset-state}
 \omega_1+\omega_2-\omega_{\mathrm{diag}}
     =\frac{2\omega_{\mathrm{rel}}-R_{\mathrm{cross}}}{h+2}.
\end{equation}
All nonnegative diagonal current modes annihilate the coset,
so its diagonal Sugawara energy is zero.  Its coset degree and
translation therefore equal the ambient degree and translation.

For an $R$-root $\alpha$, the restriction of
\eqref{eq:main-cocycle} to $\Z\alpha\otimes Q_S$ is
$(-1)^{\ip{x}{y}}$.  The relative-lattice isometry lifts by
\begin{equation}\label{eq:first-relative-gauge}
 e^{\alpha\otimes x}\longmapsto
          (-1)^{\ip{x}{x}/2}e^{(x,-x)}.
\end{equation}
The required cocycle equality is $(-1)^{(x^2+y^2-(x+y)^2)/2}=(-1)^{\ip{x}{y}}$.
This map sends $E_\alpha$ to $R_{\mathrm{cross}}$.
The inverse image of $\mathcal C(Q_S)$ is $\mathcal C_\alpha$ and has conformal vector $a_\alpha$.  On $Q_R\otimes\Z\beta$ the cocycle is trivial, and $e^{x\otimes\beta}\mapsto e^{(x,-x)}$
sends $E_\beta$ to $-R_{\mathrm{cross}}$.  This gives
$\mathcal D_\beta$ and $b_\beta$.  Both identifications preserve
the unitary forms and involutions.  The conformal states are
quasiprimary because their quadratic Heisenberg and exponential
terms are quasiprimary of ambient weight two.

By \cite[Theorem~12.1]{ACL2019},
$\mathcal C(Q)$ is the simple principal $W$-algebra at
$\ell+h=(h+1)/(h+2)$, and is rational and $C_2$-cofinite.  Its minimal-series parameters are $(h+1,h+2)$.  The branching theorem and the strong unitarity theorem \cite[Theorems~12.3 and 12.6]{ACL2019} imply that all its irreducible ordinary modules are unitary.  Regularity follows from \cite[Theorem~4.5]{ABD2004}.
For a lowest-weight vector $x$ of weight $d$ in such an irreducible
module, $\norm{L(-1)x}^2=2d\norm{x}^2$, so $d\ge0$. If $d=0$, then
$L(-1)x=0$. By Li \cite[Propositions~3.3--3.4]{Li1994}, the vector $x$ is vacuum-like and $a\mapsto a_{-1}x$ defines a nonzero module
homomorphism from the vacuum module, hence an isomorphism.
\end{proof}

\subsection{Complementary conformal vectors}

Virasoro fields associated with tensor products of simply laced
root systems were constructed by Dunne, Halliday and Suranyi
\cite{DunneHallidaySuranyi1989}. Their complementary fields
are discussed in \cite[Sections~2--3]{Suranyi1990}.
Root-lattice conformal vectors and their sums were studied by
Dong, Li, Mason and Norton \cite[Sections~2--3]{DLMN1998},
and Chen and Lam \cite[Sections~3--4]{ChenLam2014} treated
tensor lattices with an $E_8$ factor. We give the calculation
with the cocycle \eqref{eq:main-cocycle}, including the local
coset inclusions needed for regularity.

\begin{theorem}\label{thm:conformal}
The states
\begin{equation}\label{eq:global-conformal-pair}
 e=\frac{h_R\omega-E}{h_R+h_S},\qquad
 f=\frac{h_S\omega+E}{h_R+h_S}
\end{equation}
are commuting real quasiprimary Virasoro vectors, with
$e+f=\omega$ and central charges
\begin{equation}\label{eq:pair-central-charges}
 c_U=\frac{r_Rr_Sh_R}{h_R+h_S},\qquad
 c_f=\frac{r_Rr_Sh_S}{h_R+h_S}.
\end{equation}
For every root line, $a_\alpha,e-a_\alpha,f$ are pairwise
commuting real Virasoro vectors, as are $b_\beta,f-b_\beta,e$.
In rank one the corresponding difference may be zero.
Furthermore,
\begin{equation}\label{eq:positive-conformal-sums}
 e=\frac{h_S+2}{h_R+h_S}\sum_{\alpha\in\Phi_R^+}a_\alpha,
 \qquad
 f=\frac{h_R+2}{h_R+h_S}\sum_{\beta\in\Phi_S^+}b_\beta.
\end{equation}
\end{theorem}

\begin{proof}
The sum of the orthogonal projections onto the positive root lines of $R$
is $(h_R/2)\id$ by Weyl invariance and the trace $|\Phi_R^+|=r_Rh_R/2$.
It follows that $\sum_{\alpha>0}\omega_\alpha=(h_R/2)\omega$, and similarly for $S$.
Substitution in \eqref{eq:local-conformal-vectors} gives
\eqref{eq:positive-conformal-sums}. In particular, $e,f$ are real and
quasiprimary.

Fix $a=a_\alpha$ and $b=b_\beta$. The projections onto the two Heisenberg
subspaces commute and their product projects onto the line
$\R(\alpha\otimes\beta)$. Hence $(\omega_\alpha,\omega_\beta)=1/2$.
The only momenta common to $E_\alpha$ and $E_\beta$ are
$\pm\alpha\otimes\beta$, so $(E_\alpha,E_\beta)=2$. The opposite signs in
\eqref{eq:local-conformal-vectors} therefore give $(a,b)=0$.
By skew symmetry $b_1a-a_1b\in L(-1)V_1$, which is orthogonal to $a$
since $L(1)a=0$. Self-adjointness gives
$$
 (b_1a,a)=(a_1b,a)=(b,a_1a)=2(b,a)=0.
$$
By Lemma~\ref{lem:positive}, $b_1$ is nonnegative, so $b_1a=0$ and $b_ja=0$ for all $j\geq0$. The reverse products vanish by skew symmetry.

It follows that $e_jf=f_je=0$ for $j\geq0$. Hence $e_je=\omega_je$,
whose successive values are $L(-1)e,2e,0,L(2)e,0,\ldots$, and likewise for $f$. These are the Virasoro products, with central charges \eqref{eq:pair-central-charges} since $L(2)E=0$ and
$L(2)\omega=(r_Rr_S/2)\one$.
By the local coset construction, $\omega_ja=a_ja$ for $j\geq0$.
Hence $(e-a)_ja=0$, and skew symmetry gives $a_j(e-a)=0$.
Consequently $(e-a)_j(e-a)=\omega_j(e-a)$, proving the first commuting
triple. Interchanging the two families proves the second.
\end{proof}

\subsection{The commutant and its regularity}

Put $\mathcal D_0=\Lambda/L$ and define
\begin{equation}\label{eq:kernel-voas}
 U=\ker_{V_L}f_1,\qquad
 \widetilde U=\ker_{V_K}f_1.
\end{equation}
The extension $\widetilde U$ contains fields connecting the
weight-lattice sectors indexed by $\mathcal D_0$.

\begin{proposition}\label{prop:ordinary-branching}
The spaces $U$ and $\widetilde U$ are simple unitary vertex operator algebras
of CFT type with conformal vectors $e$ and $e+\omega_J$, respectively.
Their conformal gradings and translations are inherited from the
ambient lattice algebras. Both algebras are self-contragredient.
With $H_a=\ker_{V_{L+a}} f_1$, the decomposition and commutant identities are
\begin{equation}\label{eq:enriched-branching}
 \widetilde U
   =\bigoplus_{a\in\mathcal D_0}
       H_a\otimes V_{J+\gamma_R(a)},
 \qquad \Com_{\widetilde U}(V_J)=U,\qquad \Com_{\widetilde U}(U)=V_J .
\end{equation}
Each local coset $\mathcal C_\alpha$ is a unitary vertex subalgebra of $U$.
\end{proposition}

\begin{proof}
Lemma~\ref{lem:positive} identifies the two kernels with the
commutants of $\Vir(f)$ in $V_L,V_K$. The unitary coset construction
\cite[Corollary~2.8]{DongLin2014} gives their conformal vectors
and Hermitian forms. All nonnegative $f$-modes vanish on the kernels,
so conformal degree and translation agree with the ambient ones.
The degree-zero spaces are $\C\one$. The unitary adjoint module is
completely reducible \cite[Lemma~2.5(1)]{DongLin2014}. Since it is
generated by its one-dimensional vacuum space, it is irreducible.
The invariant bilinear form $(x,\phi(y))$ on each kernel is nondegenerate,
which proves self-contragredience for both $U$ and $\widetilde U$.

The lattice decomposition \eqref{eq:completion-graph} and the fact
that $f$ acts only on the first factor give the branching formula.
The auxiliary Heisenberg zero modes and positive modes remove,
respectively, auxiliary momentum and oscillators. Since
$K\cap(L\otimes\R)=L$, their joint kernel is $V_L$.
It follows that $\Com_{V_K}(V_J)=V_L$. Intersecting with
$\ker f_1$ gives $\Com_{\widetilde U}(V_J)=U$.
Conversely, a vector of $\Com_{\widetilde U}(U)$ is killed by both
$e_1$ and $f_1$, so its $L$-factor energy is zero by $L_L(0)=e_1+f_1$.
It has zero $L$-momentum and no $L$-oscillators. Since
$K\cap(J\otimes\R)=J$, we conclude that $\Com_{\widetilde U}(U)=V_J$.

For $x\in\mathcal C_\alpha$, Proposition~\ref{prop:local-cosets}
gives $(a_\alpha)_1x=L(0)x$. The two operators in
$$
             ((e-a_\alpha)_1+f_1)x=0
$$
are nonnegative by Theorem~\ref{thm:conformal} and
Lemma~\ref{lem:positive}. Hence $f_1x=0$, proving the inclusion.
\end{proof}

\begin{theorem}\label{thm:regularity}
The vertex operator algebras $U$ and $\widetilde U$ are unitary and strongly rational.  Every nonvacuum irreducible module for either algebra has strictly positive lowest conformal weight.  Their central charges are
$$
 c_U=\frac{r_Rr_Sh_R}{h_R+h_S},\qquad
 c_{\widetilde U}=c_U+\operatorname{rank}J.
$$
\end{theorem}

\begin{proof}
We apply the strong rationality criterion of Dong, Jiao and Xu
\cite[Theorem~3.1]{DongJiaoXu2026}. By Proposition~\ref{prop:ordinary-branching} the ambient algebras
$U,\widetilde U$ are simple, unitary and of CFT type.
For $U$ take the row cosets $\mathcal C_\alpha$ in Proposition~\ref{prop:local-cosets}, and for $\widetilde U$ include $V_J$ as well. These are simple regular subalgebras of CFT type
with the inherited translations. Their irreducible modules have
nonnegative lowest weights, with equality only for the vacuum
\cite{ACL2019,Dong1993}. Their conformal vectors have ambient weight
two and self-adjoint zero modes for the same inherited form.
By \eqref{eq:positive-conformal-sums}, $e$ and $e+\omega_J$ are
positive linear combinations of the respective conformal vectors.
The criterion gives both assertions on regularity and lowest weights.
The central charges follow from \eqref{eq:pair-central-charges}
and the orthogonality of $J$. This proves
Theorem~\ref{thm:intro-nahm-regularity}.
\end{proof}

\section{Twisted lattice modules and the diagonal Casimir}\label{sec:modules}

We restrict a twisted $V_K$-module to $V_L$ and construct a quotient that decomposes into twisted $V_L$-modules $M_\delta$.
The trace calculation requires a condition for each root line of $S$.
A single Casimir calculation identifies the corresponding eigenspace and gives the parafermion identification in Section~\ref{sec:ade-a-parafermion}.

\subsection{Lifts and lattice modules}

Put $d_\nu=|\nu|$ and let
$$
 P_0=d_\nu^{-1}\sum_{j=0}^{d_\nu-1}\nu^j,
 \qquad Q_0=P_0Q_R=\bigoplus_{i\in I}\Z p_i,
 \qquad p_i=P_0\alpha_i.
$$
For every positive integer $m$ write $\zeta_m=e^{2\pi i/m}$.
Here $I$ indexes the simple-root orbits. For each $i\in I$, fix
a representative $\alpha_i$ and put $O_i=\langle\nu\rangle\alpha_i$,
$m_i=|O_i|$.
The vectors $p_i$ are
linearly independent because the corresponding simple-root supports
are disjoint.  We use $P_0$ also on tensor products, where it acts on
the first factor.  In particular,
\begin{equation}\label{eq:selected-projecteds}
 \Gamma_0=P_0L=Q_0\otimes Q_S,
 \qquad \Gamma_1=P_0\Lambda=Q_0\otimes P_S,
 \qquad \mathcal D=\Gamma_1/\Gamma_0.
\end{equation}

The Heisenberg vacuum space is the joint kernel of all positive Heisenberg modes. A line in this space at a fixed momentum is called a {Heisenberg highest-weight line}. Its vectors need not have the
lowest energy of the module. We specify the lifts and their action on
these lines. Write an element of $K$ as $x=\sum_j\alpha_j\otimes x_j$,
with $x_j\in T$, and use the matrix $\mathsf B_R$ defining the
cocycle in \eqref{eq:main-cocycle}.  The matrix
$\mathsf D=\nu^t\mathsf B_R\nu-\mathsf B_R$ is skew symmetric.
The formula
\begin{equation}\label{eq:uniform-lift}
 \eta_K(x)=(-1)^{\sum_{j<k}\mathsf D_{jk}\ip{x_j}{x_k}},
 \qquad \widehat\nu(e^x)=\eta_K(x)^{-1}e^{\nu x}
\end{equation}
defines a lift since polarizing the exponent gives
$\epsilon_K(\nu x,\nu y)/\epsilon_K(x,y)$.
For a pure tensor $x=a\otimes t$, its exponent is a multiple of
$\ip tt$, and hence is even.  On $K^\nu$ the function $\eta_K$
is a character, since its coboundary is trivial there.  The fixed
lattice has the basis $(\sum_{j\in O}\alpha_j)\otimes t_b$, where $O$ runs over row orbits and $(t_b)$ is any integral basis of $T$.  These are pure tensors, so $\eta_K=1$ on $K^\nu$ and the lift is standard.
Moreover it permutes every $\alpha_j\otimes t_b$ without a phase.
Its $d_\nu$th power is a lattice character trivial on this basis, and
therefore $\widehat\nu^{d_\nu}=1$.

The map $\widehat\sigma(e^x)=e^{\sigma x}$ is a lift because
$\sigma$ preserves every pairing $\ip{x_j}{x_k}$. For the same reason
it preserves \eqref{eq:uniform-lift}, so $\widehat\nu$ and
$\widehat\sigma$ commute. They restrict to
$V_L$, preserve $e,f$, and act on $U$ and $\widetilde U$.  We set
\begin{equation}\label{eq:actual-gh}
             g=\widehat\nu^{-1},\qquad h=\widehat\sigma.
\end{equation}
Our twisted-module convention is
$Y_M(v,z)=\sum_{r\in j/N+\Z}v_rz^{-r-1}$ when
$gv=e^{2\pi i j/N}v$.  Equivalently,
$Y_M(\widehat\nu v,z)=Y_M(v,e^{2\pi i}z)$.

For the auxiliary root-lattice construction, fix a sign-valued
standard lift $\widehat\nu_R$ on $V_{Q_R}$ of order $N_R$. Write
$\widehat\nu_R(e^x)=\eta_R(x)^{-1}e^{\nu x}$ for $x\in Q_R$.
The construction works uniformly in all root types. The same
quadratic formula as in
\eqref{eq:uniform-lift}, with integral coefficients in place of the
$x_j$, first gives a sign lift.  Its restriction to $Q_R^\nu$ is a
character.  The orbit sums form a basis of $Q_R^\nu$, so multiplying
by a character of $Q_R$ makes this restriction trivial. The order
$N_R$ is $d_\nu$ or $2d_\nu$ \cite[Remark~4.1]{BakalovKac2004}.
For fields on the twisted $V_{Q_R}$-module we use the order $N_R$.
The lift relation at $(x,-x)$, together
with $\epsilon_{Q_R}(\nu x,-\nu x)=\epsilon_{Q_R}(x,-x)$, gives
\begin{equation}\label{eq:relative-phase-cancellation}
                  \eta_R(x)\eta_R(-x)=1.
\end{equation}

We recall the twisted lattice construction of Bakalov and Kac
\cite[Section~4]{BakalovKac2004}. Let $B$ be a positive definite even
lattice with a standard lift $\widehat\nu_B$ of period $N$, written
$\widehat\nu_B(e^x)=\eta_B(x)^{-1}e^{\nu x}$. Put
$\mathfrak h=B\otimes_\Z\C$,
$\mathfrak h_\vartheta=\{a\in\mathfrak h:\nu a=e^{2\pi i\vartheta}a\}$
and $x_0=P_0x$. For $x,y\in B$ set
\begin{equation}\label{eq:bk-constants}
 b_x=\frac{\norm{x_0}^2-\norm x^2}{2},\quad
 \mathcal B_N(x,y)=N^{-\ip xy}
       \prod_{j=1}^{N-1}(1-\zeta_N^j)^{\ip{\nu^jx}y},\quad
 k(x,y)=\frac{\epsilon_B(x,y)}{\mathcal B_N(x,y)}.
\end{equation}
The constant $\mathcal B_N$ has the same value for every positive
multiple $N$ of the order of $\nu$. Group the factors by residue and use
$\prod_{j=0}^{m-1}(1-t\zeta_m^j)=1-t^m$ and
$\prod_{j=1}^{m-1}(1-\zeta_m^j)=m$.
The translation operators $U_x$ and the elements $e^a$ of the fixed Cartan torus satisfy
\begin{align}
 U_xU_y&=k(x,y)U_{x+y},&
 e^aU_xe^{-a}&=e^{\ip a{x_0}}U_x\quad(a\in\mathfrak h_0),
 \label{eq:bk-ground-relations}\\
 U_{\nu x}&=\eta_B(x)U_xe^{2\pi i(b_x+x_0(0))}.
 \label{eq:bk-covariance}
\end{align}
Write $\mathscr F_B$ for the polynomial algebra on the negative
Heisenberg modes. In our convention the $\widehat\nu_B^{-1}$-twisted
fields are
\begin{equation}\label{eq:actual-bk-field}
 Y(e^x,z)=E_x^-(z)U_xz^{b_x+x_0(0)}E_x^+(z),\qquad
 E_x^\mp(z)=\exp\!\left(\mathord\pm
                 \sum_{r>0}\frac{x(\mp r)}r z^{\pm r}\right).
\end{equation}
Here $r\in N^{-1}\Z$, and $x(r)$ uses the projection of $x$ to
$\mathfrak h_{-r}$. Let $v_p$ be a Heisenberg highest-weight vector of
momentum $p$ and $P$ a homogeneous oscillator polynomial, graded by
frequency. The energy of $Pv_p$ is given by
\cite[(3.56) and (3.66)]{BEKT2023}
\begin{equation}\label{eq:lattice-energy}
 L_B(0)=\rho(B)+\tfrac12\norm p^2+\deg P,\qquad
 \rho(B)=\tfrac14\sum_{0\leq\vartheta<1}
           \vartheta(1-\vartheta)\dim\mathfrak h_\vartheta.
\end{equation}

\begin{lemma}\label{lem:permutation-module}
Suppose $\nu$ permutes an integral basis of $B$. For
$p\in(B^\nu)^*$ there is a unique simple $\widehat\nu_B^{-1}$-twisted
$V_B$-module up to isomorphism with momentum set $p+P_0B$.
It is ordinary, with one Heisenberg highest-weight line at each
such momentum.
\end{lemma}
\begin{proof}
On each basis cycle, integral coefficients of sum zero are successive
differences. Hence $B\cap\ker P_0=(1-\nu)B$. In the group acting on
the Heisenberg vacuum space, \eqref{eq:bk-covariance} reduces every
translation stabilizing the momentum to a scalar times a torus element. By
\cite[(4.46)--(4.48)]{BakalovKac2004} the stabilizer is
$\C^*\times(\mathfrak h_0/2\pi iB^\nu)$, with character
$ce^a\mapsto ce^{\ip ap}$ on a Heisenberg highest-weight vector of momentum $p$.
Inducing this character and adjoining $\mathscr F_B$ gives the
assertions on existence, uniqueness and multiplicity
\cite[Propositions~4.2--4.3, Lemma~4.7 and Remark~4.3]{BakalovKac2004}.
Ordinariness follows from \eqref{eq:lattice-energy} and positive
definiteness.
\end{proof}

\begin{proposition}\label{prop:twisted-modules}
There are simple ordinary twisted modules $\mathcal T_\nu$ for
$(V_{Q_R},\widehat\nu_R^{-1})$ and $\widetilde M$ for $(V_K,g)$
with one Heisenberg highest-weight line at each momentum of $Q_0$
and $P_0K$, respectively. Let $v_0$ and $\widetilde v_0$ span the
respective lines of momentum zero. The energy shifts are
\begin{equation}\label{eq:ground-constants}
 \rho_\nu:=\rho(Q_R)=\frac1{24}\sum_{i\in I}(m_i-m_i^{-1}),\qquad
 \rho_L:=\rho(L)=\rho(J)=r_S\rho_\nu,\qquad \rho(K)=2\rho_L.
\end{equation}
\end{proposition}
\begin{proof}
Apply Lemma~\ref{lem:permutation-module} with $p=0$.
A basis cycle of length $m$ contributes $(m-m^{-1})/24$ to
\eqref{eq:lattice-energy}. Each row cycle occurs $r_S$ times in
$L$ and $J$ and $2r_S$ times in $K$.
\end{proof}

\subsection{The twisted \texorpdfstring{$V_L$}{VL}-modules \texorpdfstring{$M_\delta$}{M-delta}}

In unscaled auxiliary coordinates the definition of $T$ gives
\begin{equation}\label{eq:projected-branching-graph}
 P_0K=\{(\gamma,j)\in\Gamma_1^2:\gamma-j\in\Gamma_0\}.
\end{equation}
The row representatives $\alpha_i$ give a $\sigma$-equivariant additive
section $s:P_0K\to K$ by
$s(\sum_i p_i\otimes t_i)=\sum_i\alpha_i\otimes t_i$.
Put $v_{\gamma,j}=U_{s(\gamma,j)}\widetilde v_0$ and define
\begin{equation}\label{eq:selected-first-modules}
 \begin{gathered}
 M_\delta=\bigoplus_{[\gamma]=\delta}\mathscr F_Lv_\gamma,\qquad
 M=\bigoplus_{\delta\in\mathcal D}M_\delta,\\
 \pi:\widetilde M\longrightarrow M,\qquad
 P Q v_{\gamma,j}\longmapsto P\,Q(0)v_\gamma ,
 \end{gathered}
\end{equation}
where $\gamma\in\Gamma_1$, $P\in\mathscr F_L$, $Q\in\mathscr F_J$
and $Q(0)$ denotes the constant term.

The $V_L$-fields preserve $j$ and act trivially on auxiliary
oscillators. For $j'-j\in\Gamma_0$ the translation by
$y=s(0,j'-j)\in J$ commutes with these fields, since
$k(J,L)=k(L,J)=1$ by \eqref{eq:main-cocycle} and orthogonality
of all translates. It sends $v_{\gamma,j}$ to
$k(y,s(\gamma,j))v_{\gamma,j'}$. This scalar is independent of
$\gamma$ in the fiber because changing $\gamma$ by $\Gamma_0$ changes
the section by an element of $L$. The identification
$v_{\gamma,j}\mapsto v_{\gamma,j'}$ therefore intertwines the fields.
The surjection $\pi$ induces a $g$-twisted $V_L$-action on $M$
preserving each $M_\delta$. By \eqref{eq:lattice-energy}, the lattice
energy of $Pv_\gamma$ is
\begin{equation}\label{eq:first-energy-subtraction}
 L_L(0)=\rho_L+\tfrac12\norm\gamma^2+\deg P .
\end{equation}
In particular $M$ is ordinary.

The map $U_x\mapsto U_{\sigma x}$, together with $\sigma$ on
Heisenberg modes and the fixed torus, preserves the relations
\eqref{eq:bk-ground-relations}--\eqref{eq:bk-covariance} and the
inducing character at zero. It therefore implements $h$ on
$\widetilde M$ fixing $\widetilde v_0$. Since $s$ commutes with
$\sigma$, this action descends through $\pi$ to
\begin{equation}\label{eq:temporal-implementer}
 \begin{gathered}
 \varphi(h)Pv_\gamma=(\sigma P)v_{\sigma\gamma},\qquad
 \varphi(h)^{|\sigma|}=1,\\
 \varphi(h)Y_M(u,z)\varphi(h)^{-1}=Y_M(hu,z)
 \quad(u\in V_L).
 \end{gathered}
\end{equation}
In particular, $\varphi(h)M_\delta=M_{\sigma\delta}$, and
$\varphi(h)v_\gamma=v_\gamma$ whenever $\sigma\gamma=\gamma$.

\subsection{The diagonal affine action}

Put $\mathfrak g_R=(V_{Q_R})_1$ and
$\mathfrak h_0=\mathfrak h_R^\nu$, where
$\mathfrak h_R=Q_R\otimes_\Z\C$.
The ordinary lattice realization gives
$V_{Q_R}=L_{\mathfrak g_R}(1,0)$, generated by its weight-one
space, and its lattice conformal vector is the Sugawara vector
\cite{FrenkelKac1980}.  Let
$\theta=\widehat\nu_R^{-1}|_{\mathfrak g_R}$.
We use the actual order $N_R$ throughout. A $\theta$-eigenvector
of eigenvalue $e^{2\pi i j/N_R}$ has current modes in
$j/N_R+\Z$.

\begin{lemma}\label{lem:root-affine-identification}
The selected lattice module is an irreducible integrable
highest-weight module for the $\theta$-twisted affine algebra, with
\begin{equation}\label{eq:affine-root-module}
 \mathcal T_\nu\simeq L(\Lambda_\nu),\qquad
 \Lambda_\nu(c)=1,\quad
 \Lambda_\nu|_{\mathfrak h_0}=0,\quad
 \Lambda_\nu(d)=0,
 \qquad d=\rho_\nu-L(0).
\end{equation}
The Heisenberg highest-weight vector $v_0$ of momentum zero is also
a highest-weight vector for the affine action.
\end{lemma}
\begin{proof}
The twisted current commutator \cite[Section~4.2]{Li1996} gives
$$
 [x(r),y(s)]=[x,y](r+s)
       +r\delta_{r+s,0}\ip xy\,c,
 \qquad [d,x(r)]=r x(r),\qquad c=1.
$$
Since the currents generate $V_{Q_R}$, the twisted iterate formula \cite[(2.32)]{Li1996} implies that every subspace stable under the current modes is a twisted submodule. Irreducibility follows from Proposition~\ref{prop:twisted-modules}.

Since $\nu$ preserves positive roots, $P_0\alpha\ne0$ for every root.
Hence the zero $\mathfrak h_0$-weight space in $\mathfrak g_R$ is
$\mathfrak h_R$ and its fixed part is $\mathfrak h_0$, a Cartan
subalgebra of $\mathfrak g_R^\theta$. With respect to the affine Cartan $\mathfrak h_0\oplus\C c\oplus\C d$,
a mode $x(r)$ of horizontal weight $p$ has affine weight of squared
norm $\norm p^2$ \cite[Ch.~8]{Kac1990}. In particular, every real
root has $p\ne0$. If $x(r)$ is a real-root vector and $v$ has
momentum $\lambda$ and energy $E$, then $x(r)^m v\ne0$ requires
$$
 E-mr\geq\rho_\nu+\tfrac12\norm{\lambda+mp}^2
$$
by \eqref{eq:lattice-energy}. This is impossible for large $m$,
giving integrability. The same energy bound kills all positive
frequencies and all zero-frequency root currents on $v_0$.
The fixed Cartan acts there by zero, proving \eqref{eq:affine-root-module}.
\end{proof}

\begin{lemma}\label{lem:affine-cartan-minimum}
On $\mathcal T_\nu^{\otimes n}$, $n\geq2$, let
$H^{(n)}=\sum_{i=1}^n L_i(0)-L_{\diag}(0)$, where $L_{\diag}(0)$
is the level-$n$ diagonal Sugawara operator \cite{KacWakimoto2005}.
The least eigenvalue of $H^{(n)}$ is $n(n-1)\rho_\nu/(h_R+n)$, with eigenspace
the diagonal affine module $L(n\Lambda_\nu)$ generated by $v_0^{\otimes n}$.
In particular, put
\begin{equation}\label{eq:local-minimum-data}
 \begin{aligned}
 v&=v_0\otimes v_0,&
 \mathcal L_\nu&=\mathrm U(\widehat{\mathfrak g}_{R,\diag})v,\\
 H_{\mathrm{cos}}&=L_1(0)+L_2(0)-L_{\diag}(0),&
 a_\nu&=\frac{2\rho_\nu}{h_R+2}.
 \end{aligned}
\end{equation}
The least eigenvalue of $H_{\mathrm{cos}}$ is $a_\nu$, and
$\ker(H_{\mathrm{cos}}-a_\nu)=\mathcal L_\nu\simeq L(2\Lambda_\nu)$.
\end{lemma}

\begin{proof}
Fix mutually dual $\theta$-eigenbases $u_a,u^a$ of $\mathfrak g_R$ and put
$$
 B_{ij}=\sum_{a,r}u_a^{(i)}(r)(u^a)^{(j)}(-r),\qquad i<j,
$$
where $r$ runs over the mode indices of $u_a$ for the lift of order $N_R$.
The sum is finite on each vector by lower truncation in the two factors.
Expanding the diagonal Sugawara state gives
$$
 (h_R+n)H^{(n)}=(n-1)\sum_i L_i(0)-\sum_{i<j}B_{ij}.
$$
Indeed, the terms within a single factor contribute $(h_R+1)\omega_i$
to $(h_R+n)\omega_{\diag}$. Currents in distinct factors have vanishing
nonnegative products, so the twisted product formula
\cite[(3.13)]{BakalovKac2004} gives precisely $B_{ij}$ for the mixed zero mode.

Use the invariant affine form with $c,d$ isotropic, $(c,d)=1$, and
$(x(r),y(s))=\delta_{r+s,0}\ip xy$, the loop modes being orthogonal to $c,d$.
The diagonal action has $c_{\diag}=\sum_i c_i$ and $d_{\diag}=\sum_i d_i$.
Use positive frequencies and a fixed positive system at frequency zero
for all actions. Write $\mathcal C_{\diag}$ and $\mathcal C_i$ for the
corresponding generalized Casimirs. In the difference
$\mathcal C_{\diag}-\sum_i\mathcal C_i$ the linear Weyl-vector terms cancel.
Polarizing the Cartan and root terms \cite[\S\S2.5--2.6]{Kac1990} gives
$$
 \tfrac12\Bigl(\mathcal C_{\diag}-\sum_i\mathcal C_i\Bigr)
 =\sum_{i<j}(B_{ij}+c_i d_j+d_i c_j).
$$
Substituting $c_i=1$ and $d_i=\rho_\nu-L_i(0)$ gives
\begin{equation}\label{eq:affine-casimir-difference}
 (h_R+n)H^{(n)}=n(n-1)\rho_\nu
       -\tfrac12\Bigl(\mathcal C_{\diag}-\sum_i\mathcal C_i\Bigr).
\end{equation}

The tensor product is integrable in category $\mathcal O$, hence completely
reducible \cite[Theorem~10.7]{Kac1990}. The Casimir on $L(\Xi)$ acts by
$C(\Xi)=(\Xi,\Xi+2\widehat\rho)$, where $\widehat\rho(\xi_j^\vee)=1$
for the simple affine roots $\xi_j$. For $\Gamma=n\Lambda_\nu$,
$C(\Gamma)=nC(\Lambda_\nu)$ since $\Lambda_\nu^2=0$ by
\eqref{eq:affine-root-module}. Any other diagonal highest weight $\Omega$
satisfies $\Gamma-\Omega=\sum_j b_j\xi_j$ with $b_j\in\N$ not all zero.
Dominance gives
$$
 C(\Gamma)-C(\Omega)=\sum_j b_j\,\frac{(\xi_j,\xi_j)}2
 \bigl(\Gamma(\xi_j^\vee)+\Omega(\xi_j^\vee)+2\bigr)>0.
$$
The weight $\Gamma$ occurs only on the line $\C v_0^{\otimes n}$.
The assertion follows from \eqref{eq:affine-casimir-difference}.
\end{proof}

\subsection{The column eigenspaces}

The conformal-state calculation of Proposition~\ref{prop:local-cosets}
is
\begin{equation}\label{eq:relative-coset-state}
 \omega_1+\omega_2-\omega_{\diag}
   =\frac{2\omega_{\mathrm{rel}}+E_{\mathrm{rel}}}{h_R+2},
 \qquad E_{\mathrm{rel}}=\sum_{\alpha\in\Phi_R}e^{(\alpha,-\alpha)}.
\end{equation}
In particular $H_{\mathrm{cos}}$ involves only relative Heisenberg coordinates and
relative lattice fields.
Let $\Pi$ project onto the vacuum of the diagonal Heisenberg
oscillators, leaving the total momentum unrestricted. It commutes
with $H_{\mathrm{cos}}$. At fixed total momentum $\mu$ this removes
a diagonal Fock factor with lowest energy $\rho_\nu+\norm\mu^2/4$.

\begin{lemma}\label{lem:local-fiber-identification}
In $M$ fix a residue $\delta\in\mathcal D$, a column root $\beta$,
and the momentum and oscillator data orthogonal to
$\mathfrak h_R\otimes\beta$. The resulting nonzero fiber is isomorphic,
as a twisted module for $V_{Q_R\otimes\Z\beta}$, to the relative space
in $\Pi(\mathcal T_\nu^{\otimes2})$ at a total momentum
$\mu=\sum_i c_ip_i$ with $c_i\in\{0,1\}$. Under this isomorphism
$(b_\beta)_1$ acts as $H_{\mathrm{cos}}$, with $a_\nu$-eigenspace
$\Pi(\mathcal L_\nu)_\mu$.
\end{lemma}

\begin{proof}
Take a momentum $\gamma=\sum_i p_i\otimes\lambda_i$ in the fiber.
In the normalized column direction $\beta/\sqrt2$ its coordinate is
$r=\sum_i\ip{\lambda_i}\beta p_i/\sqrt2$. The residue fixes momentum
differences in $\Gamma_0$, and $Q_S\cap\R\beta=\Z\beta$, so the
relative momenta form $r+\sqrt2Q_0$. Let $\mu=\sum_i c_ip_i$ be the
unique representative of $-\sqrt2r\bmod 2Q_0$ with $c_i\in\{0,1\}$.
In the tensor square the relative momenta at total charge $\mu$ are
$(2p-\mu)/\sqrt2$, $p\in Q_0$, giving the same coset.

The isometry $x\otimes\beta\mapsto(x,-x)$ identifies the restricted
cocycles, both trivial, and the lifts by \eqref{eq:uniform-lift} and
\eqref{eq:relative-phase-cancellation}. Both modules have one
Heisenberg highest-weight line at each momentum in this coset and
the full relative oscillator space.
Translations connect all these lines, so the modules are simple.
Lemma~\ref{lem:permutation-module} applied to this local lattice
identifies them. The last assertion follows from
\eqref{eq:local-conformal-vectors}, \eqref{eq:relative-coset-state}
and Lemma~\ref{lem:affine-cartan-minimum}.
\end{proof}

Define two subspaces of $M$ by
\begin{equation}\label{eq:minimum-modules}
 \mathcal H=\bigcap_{\beta\in\Phi_S^+}\ker_M((b_\beta)_1-a_\nu),
 \qquad
 \mathcal H_{\mathrm{simp}}=\bigcap_{a=1}^{r_S}
                    \ker_M((b_{\beta_a})_1-a_\nu).
\end{equation}
Write $\mathcal H_\delta=\mathcal H\cap M_\delta$.
For each column, Lemma~\ref{lem:local-fiber-identification} identifies
the Heisenberg highest-weight line of momentum zero in $M$ with
$\C(v_0\otimes v_0)$ in the tensor square. Since $v_0\otimes v_0\in
\mathcal L_\nu$, the line in $M$ lies in $\mathcal H$.
The vector $\widetilde v_0$ satisfies the same column conditions
before projection, since $\pi$ maps the $j=0$ fiber without auxiliary
oscillators isomorphically onto $M_0$.

For $u\in\widetilde U$, the positive sum
\eqref{eq:positive-conformal-sums} and Lemma~\ref{lem:positive} on
$V_K$ imply $(b_\beta)_j u=0$ for every $j\ge0$. Each $b_\beta$ is
$g$-fixed, so on $\widetilde M$ the twisted commutator formula gives
\begin{equation}\label{eq:column-commutation}
 [(b_\beta)_1,Y_{\widetilde M}(u,z)]
 =zY_{\widetilde M}((b_\beta)_0u,z)+Y_{\widetilde M}((b_\beta)_1u,z)=0.
\end{equation}
For $u\in U$ this identity descends to $M$. Both intersections
are therefore stable under the fields of $U$ and under $\varphi(h)$,
which permutes the column conditions. On $\mathcal H$, summing gives
\begin{equation}\label{eq:global-minimum-constants}
 f_1=\frac{h_R+2}{h_R+h_S}|\Phi_S^+|a_\nu
     =\frac{h_S\rho_L}{h_R+h_S}=:b_0,\qquad
 L_U(0)=L_L(0)-b_0 .
\end{equation}
Here $|\Phi_S^+|=r_Sh_S/2$. By \eqref{eq:first-energy-subtraction},
$\mathcal H$ is an ordinary $g$-twisted $U$-module. We shall prove
that the conditions for the simple roots of $S$ already determine
this space.

\section{Momentum filtrations and the trace formula}\label{sec:trace}

At each fixed lattice energy we identify the associated graded space
with a subspace of the ambient Fock space. The conditions for the
simple roots of $S$ give an upper bound. To attain it, we apply
products of fields in $\widetilde U$ and then the quotient map
$\pi$ of \eqref{eq:selected-first-modules}.

\subsection{The local minimum and its momentum filtration}

Parafermionic bases are known in the untwisted
\cite{Georgiev1995Parafermion,BKP2021} and twisted
\cite{OkadoTakenaka2023,Takenaka2023} cases. See also \cite{BKRS2023}
for twisted principal subspaces. To compute the leading components
inside the relative Fock space, we use a functional realization as in
\cite{FeiginJimboMiwaMukhinTakeyama2004,ArdonneKedemStone2006}.

For a vector-valued series $F$ in an iterated Laurent or Puiseux field
with finite-dimensional coefficient space $E$, write $\operatorname{Coeff}(F)$
for the span of its coefficients. Then
\begin{equation}\label{eq:coefficient-span}
 \operatorname{Coeff}(F)^\perp
   =\{\ell\in E^*:\ell(F)=0\}.
\end{equation}
Neither multiplication by a nonzero scalar series nor a change of
expansion of a rational function affects this span.
For independent variables $X=(X_k)_{k\ge1}$ put
$$
 H_X(t)=\exp\left(\sum_{k\ge1}X_kt^k/k\right)
       =\sum_{j\ge0}h_j(X)t^j,\qquad
 \mathcal P_n(X)=\Span\left\{\prod_{a=1}^nh_{j_a}(X):j_a\ge0\right\}.
$$
Here $h_0=1$, $\mathcal P_0=\C$ and $\mathcal P_n=0$ for $n<0$.
The products indexed by partitions of length at most $n$ form a basis,
since $h_j=X_j/j$ plus a polynomial in lower variables for $j>0$
\cite[Ch.~I, \S2]{Macdonald1995}.

Take $\mu=\sum_i c_ip_i$, $c_i\in\{0,1\}$, as in
Lemma~\ref{lem:local-fiber-identification}. Let $\Omega_\mu[N]$ be the
part of $\Pi(\mathcal L_\nu)$ of total charge $\mu$ and relative energy
$\rho_\nu+N$. Its total energy is $2\rho_\nu+\norm\mu^2/4+N$.
In relative coordinates use
\begin{equation}\label{eq:local-alphabets}
 X_{i,k}=m_i(\alpha_i/\sqrt2)(-k/m_i),\qquad
 \deg X_{i,k}=k/m_i,\qquad k\ge1 .
\end{equation}
At each frequency the nonzero Fourier projections of the representatives
give a basis, one per contributing orbit. Filter increasingly by the
height $H(r)=\sqrt2\ip{\rho_R}r$ of the relative momentum $r$, where
$\rho_R$ is the Weyl vector. We identify the associated graded space
with the space of leading components. The leading component of a vector
is the sum of its terms of maximal height.

\begin{theorem}\label{thm:local-character}
The filtration by the length of projected words in the positive and
negative simple-root currents equals the height filtration, and
\begin{equation}\label{eq:local-embedded-gr}
 \gr_H\Omega_\mu[N]=
 \bigoplus_{\substack{n_i\ge0\\u=\sum_i n_ip_i\equiv\mu\ (2Q_0)}}
 v_{u/\sqrt2}
 \left[\bigotimes_i\mathcal P_{n_i}(X_i)\right]_{N-\norm u^2/4}.
\end{equation}
Here $v_r$ spans the Heisenberg highest-weight line of relative
momentum $r$. Brackets select the indicated oscillator degree and
give zero if it is absent.
\end{theorem}
\begin{proof}
Write $J_\alpha(z)$ for the sum of the two copies of
$Y_{\mathcal T_\nu}(e^\alpha,z)$ and $P_N$ for the relative energy
projection. Put $F_{-1}=0$ and let $F_s$ be spanned by the coefficients of
$$
 P_N\Pi\prod_{a=1}^t J_{\epsilon_a\alpha_{i_a}}(z_a)v,\qquad
 t\le s,\quad\epsilon_a=\pm1,\quad \sum_a\epsilon_ap_{i_a}=\mu .
$$
These spaces exhaust $\Omega_\mu[N]$. Indeed, by covariance the currents
for the orbit representatives determine the simple-root currents of
both signs.
Write $x_{(t)}$ for the $\theta$-eigencomponent with eigenvalue
$e^{2\pi it}$. Since
$$
 [x,y]_{(r)}=\sum_{t\in N_R^{-1}\Z/\Z}
                [x_{(t)},y_{(r-t)}],
$$
the sum of the commutators at frequencies $t,r-t$ gives the mode
of $[x,y]$ at frequency $r$, up to a scalar for $r=0$.
Here each $t$ may be lifted arbitrarily to $N_R^{-1}\Z$.
The ordinary simple-root brackets therefore generate all root and
Cartan modes. The projections preserve the Cartan component by
Lemma~\ref{lem:affine-cartan-minimum} and \eqref{eq:relative-coset-state}.
Write $n_i=|\{a:i_a=i\}|$ and $u=\sum_i n_ip_i$. If
$n_i\equiv c_i\bmod 2$ for each $i$, assigning the negative sign to
exactly $(n_i-c_i)/2$ currents of color $i$ gives total charge $\mu$.

Consider a word of length $s$. Put $y_a=z_a^{1/m_{i_a}}$ on the
actual $N_R$th-root cover. For $i=i_a$, $j=i_b$,
$d=\gcd(m_i,m_j)$ and $A_t=\ip{\nu^t\alpha_i}{\alpha_j}$, the pair
factor for two positive currents in one tensor factor is
\begin{equation}\label{eq:uniform-current-kernel}
 K_{ab}=k(\alpha_i,\alpha_j)
 \prod_{t=0}^{d-1}
 \left(y_a^{m_i/d}-\zeta_d^t y_b^{m_j/d}\right)^{A_t}.
\end{equation}
Indeed, commuting the exponentials in \eqref{eq:actual-bk-field}
gives $\prod_{t=0}^{N_R-1}(1-\zeta_{N_R}^t(z_b/z_a)^{1/N_R})^{A_t}$.
The zero mode contributes $z_a^{\ip{p_i}{p_j}}$, where
$\ip{p_i}{p_j}=d^{-1}\sum_{t=0}^{d-1}A_t$. Since $A_t$ has period $d$,
grouping residues modulo $d$ gives \eqref{eq:uniform-current-kernel}.
Reversal multiplies the product by
$\prod_{t=0}^{N_R-1}(-\zeta_{N_R}^{-t})^{A_t}
=k(\alpha_i,\alpha_j)/k(\alpha_j,\alpha_i)$ by \eqref{eq:bk-constants},
so $K_{ba}=K_{ab}$ as rational functions.

Assign particle $a$ to tensor factor $\delta_a=\pm1$ and set
$\tau_a=\epsilon_a\delta_a$. By bimultiplicativity in
\eqref{eq:bk-ground-relations}, the exponent of $K_{ab}$ is
$\epsilon_a\epsilon_b\one_{\delta_a=\delta_b}
=(\epsilon_a\epsilon_b+\tau_a\tau_b)/2$.
Divide out the one-body powers $\prod_a z_a^{b_{\alpha_{i_a}}}$
and the pair product for all $\tau_a=1$. By \eqref{eq:coefficient-span}
the resulting expression has the same coefficient span and equals
$$
 R_{\mathbf n}=\sum_{\tau\in\{\pm1\}^s}
 \left(\prod_{\substack{a<b\\\tau_a\ne\tau_b}}K_{ab}^{-1}\right)
 v_\tau\left[\prod_a H_{X_{i_a}}(y_a)^{\tau_a}\right]_{N-\norm{w_\tau}^2/4},
 \qquad w_\tau=\sum_a\tau_ap_{i_a}.
$$
Indeed $\Pi$ removes the diagonal creators. Lifting $p_i$ linearly to
$\widehat p_i=\alpha_i$, the endpoint labels in the two factors are
$x_\pm=(\widehat\mu\pm\widehat w_\tau)/2$, so
$v_\tau=U_{x_+}v_0\otimes U_{x_-}v_0$. The expression is independent
of the initial signs and separately symmetric in the variables of each
color. Energy projection makes the bracket a polynomial.
For fixed $\mathbf n$, reordering the currents only relabels the
variables of $R_{\mathbf n}$ and changes the expansion of the same
rational function. By \eqref{eq:coefficient-span}, all such orderings
therefore give the same coefficient span.
The same identity shows that $R_{\mathbf n}$ is an $F_s$-valued
rational function. We may therefore specialize its regular parts in
the finite-dimensional quotient $F_s/F_{s-1}$.

The only positive exponent in the product in \eqref{eq:uniform-current-kernel}
occurs for $i=j$, $t=0$, and equals two. The poles of $R_{\mathbf n}$
can therefore occur only along same-color diagonals and have order
at most two. In particular
the middle orbit of $A_{2l}$ contributes $(y_a-y_b)^2/(y_a+y_b)$
to $K_{ab}$ apart from its constant. Multiply by $(y_a-y_b)^2$
and specialize at a generic point of $y_a=y_b$ of color $i$.
Only the assignments with $\tau_a=-\tau_b$ contribute. The two
creation factors cancel, and deleting the pair preserves $w_\tau$
and the endpoints $x_\pm$. Each remaining index $c$ contributes
one factor involving the deleted pair, either $K_{ac}^{-1}$ or
$K_{bc}^{-1}$ by symmetry of the kernel. These agree at $y_a=y_b$
since $i_a=i_b$. The result is a scalar rational function times
$R_{\mathbf n-2\mathbf e_i}$. This shorter word is
admissible by the parity condition. Modulo $F_{s-1}$ the double-pole
coefficient vanishes, and symmetry rules out a simple pole.
Hence the image of $R_{\mathbf n}$ in $F_s/F_{s-1}$ is a separately symmetric polynomial.
Giving $y_a$ weight $1/m_{i_a}$, its degree is
$N-\norm u^2/4$. Indeed, for $A=\sum_{\tau_a=1}p_{i_a}$ and $B=u-A$
the inverse kernels have degree $-\ip AB$ and $w_\tau=A-B$.

Separate symmetry bounds the number of independent coefficients by
the number of tuples $(\lambda_i)$ of partitions of lengths at most
$n_i$ and weighted size $\sum_i|\lambda_i|/m_i=N-\norm u^2/4$,
by the monomial symmetric basis \cite[Ch.~I, \S2]{Macdonald1995}.
Since $\ip{\rho_R}{p_i}=1$, only $\tau_a=1$ for every $a$ reaches
height $s$, and shorter words have smaller height. The coefficients
at height $s$ are exactly the products of the $h_j$ counted above
acting on $v_{u/\sqrt2}$. Distinct occupations have distinct momenta.
Projection to height $s$ therefore attains the bound summed over
$|\mathbf n|=s$ and is injective on $F_s/F_{s-1}$.
Every nonzero vector therefore has height equal to the least $s$
for which it belongs to $F_s$. This proves both assertions.
\end{proof}

\subsection{A height for the fundamental weights}\label{subsec:height}

We need a single height function for which every fundamental weight
is the unique momentum of maximal height in a suitable vector.
Let $C$ be the set of vertices of $S$ whose deletion leaves a disjoint
union of paths, possibly empty. This set is stable under all diagram
automorphisms and nonempty, since it contains every vertex in type
$A$ and the trivalent vertex in types $D,E$. Define
\begin{equation}\label{eq:column-height}
 \chi=\sum_{c\in C}\varpi_c,\qquad
 \mathbf h(\lambda)=(\ip{\chi}{\lambda},\ip{\rho_S}{\lambda})
\end{equation}
with the lexicographic order. Here $\rho_S=\sum_a\varpi_a$, so
$\mathbf h(\beta_a)>0$ for every simple root.

\begin{lemma}\label{lem:height}
If $\mu\in\varpi_a+Q_S$ and $\norm\mu^2\le\norm{\varpi_a}^2$,
then $\mathbf h(\mu)<\mathbf h(\varpi_a)$ unless $\mu=\varpi_a$.
\end{lemma}
\begin{proof}
Write $z=\mu-\varpi_a=\sum_b s_b\beta_b\ne0$ and
$Q(z)=\norm z^2/2$. Then $Q(z)\le-s_a$. Splitting $z=z^+-z^-$
into its positive and negative parts in the simple-root basis gives
$Q(z)\ge Q(z^+)+Q(z^-)$ by the signs of the off-diagonal entries.

If every $s_c$ for $c\in C$ is negative, the first height coordinate
decreases. Otherwise delete a vertex $c\in C$ with $s_c\ge0$.
The support of $z^-$ lies on the remaining paths. On a path with
nonnegative integral coefficients $d_1,\ldots,d_m$ and
$d_0=d_{m+1}=0$, its contribution to $Q(z^-)$ is
$$
 \tfrac12\sum_{j=0}^m(d_{j+1}-d_j)^2
 \ge\tfrac12\sum_{j=0}^m|d_{j+1}-d_j|
 \ge\max_j d_j .
$$
Hence $Q(z^-)\ge-s_a$, forcing $z^+=0$. Now $\ip{\chi}z\le0$ and
$\ip{\rho_S}z<0$.
\end{proof}

\begin{proposition}\label{prop:fundamental-vectors}
For a simple root $\alpha$ of $R$ and each $a$ there is a homogeneous
vector $u_{\alpha,a}\in V_{L+\alpha\otimes\varpi_a}$ of energy
$\norm{\varpi_a}^2$ killed by all $f_j$, $j\ge0$. It has oscillators
only along $\alpha\otimes(Q_S\otimes\C)$. Its component at
$\alpha\otimes\varpi_a$ is $e^{\alpha\otimes\varpi_a}$, and every
other momentum is $\alpha\otimes\mu$ with
$\mathbf h(\mu)<\mathbf h(\varpi_a)$.
\end{proposition}

\begin{proof}
Put $Q=Q_S$ and $\lambda=\varpi_a$. Consider the tensor product
$V_{Q+\lambda}\otimes V_{Q-\lambda}$ of two level-one modules,
with the diagonal affine action at level two. The diagonal
Heisenberg highest space of charge zero has momenta $(\mu,-\mu)$
for $\mu\in Q+\lambda$ and only relative oscillators. By
\eqref{eq:first-relative-gauge} this is the module with momenta
$\alpha\otimes(Q+\lambda)$ for $V_{\Z\alpha\otimes Q}$. Fixing the
image of one Heisenberg highest-weight vector determines the
identification by lattice translations, in agreement with the
classification of lattice modules by dual-lattice cosets
\cite{Dong1993}. The relative conformal operator $(a_\alpha)_1$
is the total energy minus the diagonal affine Sugawara energy.

We apply the generalized PRV theorem
\cite[Corollaire~3]{Mathieu1989} to $t=e^\lambda\otimes e^{-\lambda}$.
Let $\gamma$ be a shortest element of $Q+\lambda$. Since the Weyl
group preserves this coset, we may take $\gamma$ dominant. Its pairing with
the highest root is at most one, since otherwise subtracting that
root decreases the norm. In the level-one lattice realization
\cite{FrenkelKac1980}, $e^\gamma$ is highest and $e^{-\gamma}$ is
extremal in the opposite module. Root-lattice translations by
$\pm(\lambda-\gamma)$ make the two factors of $t$ extremal.
For $d=-L(0)+\norm\gamma^2/2$ in each factor their weights sum to
the dominant affine weight
\begin{equation}\label{eq:prv-weight}
 \Xi=2\Lambda_0-(\norm\lambda^2-\norm\gamma^2)\delta_{\mathrm{aff}},
\end{equation}
where $\Lambda_0$ is the level-one vacuum weight and
$\delta_{\mathrm{aff}}(d)=1$. A common affine Weyl representative
makes the first factor highest and carries the sum into the orbit
of $\Xi$. The diagonal cyclic module generated by $t$ is stable
under affine Weyl representatives by integrability. By
\cite[Corollaire~3, p.~59]{Mathieu1989}, this cyclic module
contains a copy of $L(\Xi)$.

The grade-wise orthogonal projection $P$ onto this copy commutes
with the currents, since the adjoints of currents are currents.
Cyclicity gives $Pt\ne0$ and $(Pt,t)=\norm{Pt}^2$. Its weight
$\Xi$ makes $Pt$ affine highest with finite highest weight zero.
In particular it belongs to the diagonal Heisenberg highest space
of charge zero and has diagonal Sugawara energy zero. Its total
energy is $\norm\lambda^2$, so each $(\mu,-\mu)$ in its support
has $\norm\mu^2\le\norm\lambda^2$. At $\mu=\lambda$ only the
Heisenberg highest-weight line $\C t$ occurs.
Lemma~\ref{lem:height} gives the strict inequality for all other momenta.

Using \eqref{eq:ordinary-module-gauge}, transport $Pt$ to the root line
and tensor it with the vacuum of the orthogonal Heisenberg Fock space.
Normalize the coefficient of $e^{\alpha\otimes\varpi_a}$ to one.
On the resulting vector $(a_\alpha)_1$
equals the ambient energy. The two nonnegative operators
$(e-a_\alpha)_1$ and $f_1$ sum to zero on it by
Theorem~\ref{thm:conformal}. Lemma~\ref{lem:positive} now gives
the required annihilation.
\end{proof}

\subsection{The simultaneous filtration}

For the oscillator variables in $\mathscr F_L$, put
\begin{equation}\label{eq:global-alphabets}
 X_{i,a,k}=m_i(\alpha_i\otimes\varpi_a)(-k/m_i),
 \qquad \deg X_{i,a,k}=k/m_i,
 \qquad \gamma(\mathbf n)=\sum_{i,a}n_{i,a}p_i\otimes\varpi_a.
\end{equation}
These are independent oscillator coordinates by the Fourier basis
of the row orbits and the fundamental-weight basis of the columns.
Filter by the lexicographic height
\begin{equation}\label{eq:global-order}
 \xi(\gamma)=
 (\ip{\rho_R\otimes\chi}{\gamma},\ip{\rho_R\otimes\rho_S}{\gamma}).
\end{equation}
The height $\xi$ is invariant under both diagram actions. Only
finitely many momenta occur at each lattice energy. As before, the
leading component of a vector is the sum of its terms of maximal height.

\begin{theorem}\label{thm:character}
The spaces $\mathcal H$ and $\mathcal H_{\mathrm{simp}}$ coincide.
For every residue $\delta\in\mathcal D$ and lattice energy $d$,
\begin{equation}\label{eq:global-sector-gr}
 \gr_\xi\mathcal H_\delta[d]
 =\bigoplus_{\substack{\mathbf n\geq0\\{}[\gamma(\mathbf n)]=\delta}}
 v_{\gamma(\mathbf n)}
 \left[\bigotimes_{i,a}\mathcal P_{n_{i,a}}(X_{i,a})\right]_
                     {d-\rho_L-\norm{\gamma(\mathbf n)}^2/2}.
\end{equation}
This is an equality of subspaces of the Fock space, equivariant
under $\varphi(h)$ on the sum over $\delta$. Every sector is nonzero.
\end{theorem}

\begin{proof}
Let $\mathcal B$ denote the sum of the right sides of
\eqref{eq:global-sector-gr} over all residues and energies.
For each row representative $\alpha_i$ take the charged state
$$
 \widetilde u_{i,a}=u_{\alpha_i,a}\otimes e^{\alpha_i\otimes j_a}
       \in\widetilde U,\qquad t_a=(\varpi_a,j_a)\in T .
$$
Membership follows from Proposition~\ref{prop:fundamental-vectors}
and \eqref{eq:enriched-branching}. Let $W$ be the span of the
$L_L(0)$-homogeneous components of the coefficients of
\begin{equation}\label{eq:charged-word}
 \pi\left(\prod_{i,a}\prod_{c=1}^{n_{i,a}}
       Y_{\widetilde M}(\widetilde u_{i,a},z_{i,a,c})\,
       \widetilde v_0\right),
\end{equation}
in a fixed order, including the empty word.
By \eqref{eq:column-commutation} all the word coefficients satisfy
the column conditions before projection. The map $\pi$ intertwines
the $V_L$-fields, and $L_L(0)$ commutes with every $(b_\beta)_1$.
Hence $W\subseteq\mathcal H\subseteq\mathcal H_{\mathrm{simp}}$.
We prove the two outer inclusions in
\begin{equation}\label{eq:filtration-inclusions}
 \mathcal B\subseteq\gr_\xi W\subseteq\gr_\xi\mathcal H
   \subseteq\gr_\xi\mathcal H_{\mathrm{simp}}\subseteq\mathcal B .
\end{equation}

\smallskip\noindent
\emph{Upper bound.}
Write an arbitrary momentum as $\gamma=\gamma(\mathbf n)$ with
integral $n_{i,a}$.
For a simple root $\beta_a$ of $S$, decompose $\gamma$ as
\begin{equation}\label{eq:global-spectator-splitting}
 \gamma=\frac12\sum_i n_{i,a}p_i\otimes\beta_a+s_a,
 \qquad
 s_a=\sum_{i,b\ne a}
 \left(n_{i,b}-\tfrac12(C_S)_{ba}n_{i,a}\right)p_i\otimes\varpi_b.
\end{equation}
Fix its residue, the orthogonal momentum $s_a$ and an orthogonal
oscillator monomial. By Lemma~\ref{lem:local-fiber-identification}
the local coefficient of a vector in $\mathcal H_{\mathrm{simp}}$
lies in the projected Cartan component. The relative momentum is
$r=\sum_i n_{i,a}p_i/\sqrt2$ and
$$
 \xi(\gamma)=\xi(s_a)+\tfrac12\mathbf h(\beta_a)\sum_i n_{i,a}.
$$
Since $\mathbf h(\beta_a)>0$, a component of maximal $\xi$-height
also has maximal relative height for the fixed orthogonal data.
By Theorem~\ref{thm:local-character}, $n_{i,a}\ge0$ and the
partition-length bounds apply to the oscillator variables
\begin{equation}\label{eq:global-alphabet-shear}
 A_{i,a,k}=\frac{m_i}{2}(\alpha_i\otimes\beta_a)(-k/m_i)
        =X_{i,a,k}+\frac12\sum_{b\ne a}(C_S)_{ba}X_{i,b,k}.
\end{equation}
The $X_{i,b,k}$ with $b\ne a$ are orthogonal to this column.
Let $B$ be the polynomial ring in these remaining variables. Then
$$
 B\mathcal P_n(X+Y)=B\mathcal P_n(X)\quad(Y_k\in B),
$$
since $H_{X+Y}(t)=H_X(t)H_Y(t)$ and $H_Y(t)$ is invertible
over $B$. In \eqref{eq:global-alphabet-shear} the substitution
preserves degrees, so the bounds in $A_{i,a}$ and $X_{i,a}$ are
equivalent over $B$.
For all $a$ these conditions now select monomials in one common
basis of products of the $h_j(X_{i,a})$. Their intersection is
exactly the indicated space in $\mathcal B$.

\smallskip\noindent
\emph{Lower bound.}
Since $\ip{\rho_R}{p_i}=1$, Proposition~\ref{prop:fundamental-vectors}
implies that after row projection the unique momentum of maximal
height in $\widetilde u_{i,a}$ comes from the term
$e^{\alpha_i\otimes t_a}$. Lattice momenta add under products, so
only these exponential terms contribute at the prescribed height in
\eqref{eq:charged-word}.
Set $y_{i,a,c}=z_{i,a,c}^{1/m_i}$. Normal ordering
\eqref{eq:actual-bk-field} and then applying $\pi$ give at that height
\begin{equation}\label{eq:enlarged-pure-word}
 \Psi(\mathbf y)\,v_{\gamma(\mathbf n)}
       \prod_{i,a}\prod_{c=1}^{n_{i,a}} H_{X_{i,a}}(y_{i,a,c}).
\end{equation}
Here $\Psi$ is a nonzero scalar Puiseux series from the lattice
translations, zero modes and contractions. The auxiliary creation
exponentials have constant term one. We form the product in
$\widetilde M$ before applying $\pi$, which takes the constant term
in the auxiliary oscillators.

Fixing the lattice energy $d$ selects precisely the oscillator degree in
\eqref{eq:global-sector-gr}. By \eqref{eq:coefficient-span} the
scalar $\Psi$ does not change the coefficient span in this finite
space. Since $h_0=1$, every monomial satisfying the length bounds
occurs as the entire leading component of a finite linear combination
of coefficients.
This proves the first inclusion of \eqref{eq:filtration-inclusions}.

The filtrations are finite at each lattice energy, giving
$W=\mathcal H=\mathcal H_{\mathrm{simp}}$ and
\eqref{eq:global-sector-gr} on restriction to each residue.
Adding a sufficiently large multiple of $2\rho_S\in Q_S$ to each
row weight gives a dominant representative in every residue.
The empty partitions therefore give a nonzero symbol in each sector.
Finally, by \eqref{eq:temporal-implementer}, $\varphi(h)$ permutes the
vectors $v_\gamma$ and the oscillator variables and preserves height.
This proves equivariance.
\end{proof}

\subsection{The trace formula}

We now take the trace with the specified insertion.  Put
\begin{equation}\label{eq:trace-modules}
 \mathcal H
       =\bigoplus_{\delta\in\mathcal D}\mathcal H_\delta,
 \qquad
 Z_{\nu,\sigma}(\tau)
       =\Tr_{\mathcal H}
                       \varphi(h)\,q^{L_U(0)-c_U/24},
 \quad q=e^{2\pi i\tau}.
\end{equation}
The finite direct sum is an ordinary $g$-twisted $U$-module.
Nonfixed sector orbits have zero trace under $\varphi(h)$ on every
finite conformal weight space.
\Needspace{7\baselineskip}
Let $I'$ index the simple-root orbits $O_a$ of $\sigma$, with lengths
$\ell_a$.  Define
\begin{equation}\label{eq:orbit-grams-trace}
 \begin{gathered}
 \overline\beta_a=\frac1{\ell_a}\sum_{b\in O_a}\beta_b,
 \qquad w_a=\sum_{b\in O_a}\varpi_b,\\
 G_\nu=(\ip{p_i}{p_j}),\qquad
 G_\sigma=(\ip{\overline\beta_a}{\overline\beta_b}),\qquad
 M_\nu=\diag(m_i),\quad M_\sigma=\diag(\ell_a).
 \end{gathered}
\end{equation}
The vectors $w_a$ are dual to $\overline\beta_a$, since
$\ip{\overline\beta_a}{w_b}=\delta_{ab}$. Hence their Gram
matrix is $G_\sigma^{-1}$.

\begin{theorem}\label{thm:trace-formula}
The trace \eqref{eq:trace-modules} is
\begin{equation}\label{eq:intrinsic-orbit-trace}
 Z_{\nu,\sigma}(\tau)=q^{C_{\mathrm{orb}}}
 \sum_{n_{i,a}\geq0}
 \frac{q^{\frac12\mathbf n^t(G_\nu\otimes G_\sigma^{-1})\mathbf n}}
      {\displaystyle\prod_{i,a}
          (q^{\ell_a/m_i};q^{\ell_a/m_i})_{n_{i,a}}},
 \qquad
 C_{\mathrm{orb}}
   =-\frac{h_R\Tr(M_\nu^{-1}\otimes M_\sigma)}
                         {24(h_R+h_S)}.
\end{equation}
The coordinates of $\mathbf n=(n_{i,a})$ are ordered first by
$i\in I$ and then by $a\in I'$.
\end{theorem}
\begin{proof}
At fixed energy the trace equals the trace on the associated graded.
By \eqref{eq:temporal-implementer}, $\varphi(h)$ fixes $v_\gamma$
whenever $\sigma\gamma=\gamma$ and sends $h_j(X_{i,b})$ to
$h_j(X_{i,\sigma b})$.
Only occupations and partitions constant on each column orbit
contribute. The momentum for that orbit is $n_{i,a}p_i\otimes w_a$,
giving the stated quadratic form. The oscillator factor for
$n=n_{i,a}$ is
$$
 [t^n]\prod_{j\ge0}(1-tq^{\ell_a j/m_i})^{-1}
      =\frac1{(q^{\ell_a/m_i};q^{\ell_a/m_i})_n}
$$
by the generating function for partitions of length at most $n$
\cite[Ch.~I, \S1]{Macdonald1995}.

The constant is $\rho_L-b_0-c_U/24$. By
\eqref{eq:ground-constants}, \eqref{eq:global-minimum-constants}
and \eqref{eq:pair-central-charges},
$$
 \rho_L-b_0-\frac{c_U}{24}
 =\frac{h_R}{h_R+h_S}
       \left(r_S\rho_\nu-\frac{r_Rr_S}{24}\right)
 =-\frac{h_Rr_S}{24(h_R+h_S)}\sum_i m_i^{-1}.
$$
Since $\sum_a\ell_a=r_S$, this is $C_{\mathrm{orb}}$.
For $|q|<1$ the positive definite quadratic form and the estimates
$$
 |(q^s;q^s)_n|\geq\prod_{k=1}^n(1-|q|^{sk})
                \geq\prod_{k=1}^\infty(1-|q|^{sk})>0\qquad(s>0)
$$
give normal convergence on $\HH$, so the formal identity holds
there as an identity of holomorphic functions.
\end{proof}

\begin{corollary}\label{cor:ade}
For simply laced $R,S$,
$$
 F_{R,S}(\tau)=\sum_{a\in\mathcal D_0}
       \Tr_{H_a}q^{L_U(0)-c_U/24},
 \qquad H_a=\ker_{V_{L+a}}f_1\ne0 .
$$
\end{corollary}
\begin{proof}
For $\nu=\sigma=\id$, $P_0=\id$ and $M_a=V_{L+a}$ in
\eqref{eq:ordinary-module-gauge}. Here $a_\nu=0$, so
\eqref{eq:positive-conformal-sums} and Lemma~\ref{lem:positive}
give $\mathcal H_a=H_a$. The two Gram matrices are $C_R,C_S$
and all orbit lengths are one. Apply Theorems~\ref{thm:character}
and~\ref{thm:trace-formula}.
\end{proof}

\section{Modularity for all Dynkin pairs}\label{sec:modularity}

For each diagram $X$ in \eqref{eq:intro-diagram-table},
Table~\ref{tab:folds} lists the simply laced diagram $R_X$ before
folding and its diagram automorphism $\nu_X$ \cite[Ch.~8]{Kac1990}.
For $T_r$ we follow the tadpole convention of
\cite[Section~1]{SunWang2026}. The positive number $\kappa_X$ in
the last column fixes the normalization of the averaged roots.

\begin{table}[ht]
\centering
\caption{Simply laced diagrams before folding, automorphisms and simple-root orbit lengths.}\label{tab:folds}
\begin{tabular}{ccclc}
\toprule
$X$&$R_X$&$\nu_X$&$(m_i)_i$&$\kappa_X$\\
\midrule
$A,D,E$&$X$&identity&$(1,\ldots,1)$&$1$\\
$B_r$&$D_{r+1}$&end-node interchange&$(1,\ldots,1,2)$&$2$\\
$C_r$&$A_{2r-1}$&reflection&$(2,\ldots,2,1)$&$2$\\
$F_4$&$E_6$&reflection&$(1,1,2,2)$&$2$\\
$G_2$&$D_4$&triality&$(3,1)$&$3$\\
$T_r$&$A_{2r}$&reflection&$(2,\ldots,2)$&$2$\\
\bottomrule
\end{tabular}
\end{table}

For $F_4$, label the $E_6$ edges by
$1$--$3$--$4$--$5$--$6$ and $2$--$4$, and order the orbits as
$(\{2\},\{4\},\{3,5\},\{1,6\})$.
For $G_2$ the three outer vertices form the first orbit.
For $T_r$ the adjacent middle vertices form the last
orbit. For $B_2$, the dual of $C_2$ with the same vertex indices,
the diagram before folding is $D_3\cong A_3$. The fixed middle
vertex forms the first orbit and the two end vertices the second.

\begin{lemma}\label{lem:fold-data}
For the data of Table~\ref{tab:folds},
\begin{equation}\label{eq:spatial-fold}
 G_{\nu_X}=\kappa_X^{-1}C_XD_X,\qquad
 M_{\nu_X}=\kappa_XD_X^{-1},\qquad
 h_{R_X}=h_X.
\end{equation}
\end{lemma}

\begin{proof}
For two simple-root orbits $O_i,O_j$ the defining formula is
\begin{equation}\label{eq:orbit-edge-formula}
 \ip{p_i}{p_j}=
 \frac1{m_im_j}\sum_{\alpha\in O_i,\ \beta\in O_j}
                                              \ip{\alpha}{\beta}.
\end{equation}
For distinct orbits the numerator is minus the number of edges
between them. The diagonal entry is $2/m_i$ when the vertices in
the orbit are pairwise nonadjacent. The middle orbit of $A_{2r}$
contains one edge and has diagonal entry $1/2$. These rules give
every entry of $G_{\nu_X}$ directly. Multiplying column $j$ of $G_{\nu_X}$ by $m_j$ gives the corresponding
column of $C_X$ in the convention of Section~1.1, with last diagonal
entry $1$ for $T_r$. The listed lengths give $M_{\nu_X}=\kappa_XD_X^{-1}$.
Finally, the Coxeter numbers of the diagrams before folding are
$h_{D_{r+1}}=h_{A_{2r-1}}=2r$,
$h_{E_6}=12$, $h_{D_4}=6$, and $h_{A_{2r}}=2r+1$,
as required.
\end{proof}

For the second factor, index the vertices of the dual diagram
$Y^\vee$ by those of $Y$ so that
\begin{equation}\label{eq:indexed-dual}
 C_{Y^\vee}=C_Y^t,\qquad
 D_{Y^\vee}=d_{\max}(Y)D_Y^{-1},\qquad
 d_{\max}(Y)=\max_a d_a(Y).
\end{equation}
For $B,C$ this exchanges the two types. For $F_4$ the vertex order
is reversed, and for $G_2$ the vertices are interchanged. The
simply laced and tadpole matrices are self-dual. In every row,
$\kappa_{Y^\vee}=\kappa_Y$ and $h_{Y^\vee}=h_Y$.

\begin{proof}[Proof of Theorem~\ref{thm:intro-main}]
Take $(R,\nu)=(R_X,\nu_X)$ and $(S,\sigma)=(R_{Y^\vee},\nu_{Y^\vee})$.
Set $t_Y=\kappa_Y/d_{\max}(Y)$ and $\lambda=\kappa_X/t_Y$.
Then $t_Y=1$ for ordinary Dynkin diagrams and $t_Y=2$ for tadpoles.
Lemma~\ref{lem:fold-data} and \eqref{eq:indexed-dual} give
$$
 G_\nu=\kappa_X^{-1}C_XD_X,\quad M_\nu^{-1}=\kappa_X^{-1}D_X,
 \qquad G_\sigma^{-1}=t_YC_Y^{-1}D_Y,\quad M_\sigma=t_YD_Y .
$$
Here $D_Y(C_Y^t)^{-1}=C_Y^{-1}D_Y$ by symmetrizability.
Consequently
$$
 \lambda(G_\nu\otimes G_\sigma^{-1})=A(X,Y)D(X,Y),\qquad
 \lambda(M_\nu^{-1}\otimes M_\sigma)=D(X,Y).
$$
Taking the trace in the second identity and using $h_R=h_X$,
$h_S=h_Y$ gives $\lambda C_{\mathrm{orb}}=C(X,Y)$. With these
parameters, Theorem~\ref{thm:trace-formula} gives
\begin{equation}\label{eq:all-parameter-match}
 F_{X,Y}(\tau)=Z_{\nu,\sigma}(\lambda\tau).
\end{equation}

Following the fixed-point argument of Dong and Ren
\cite[Lemma~4.3]{DongRenCongruence2018}, let $G=\langle g,h\rangle$
act on $U$ and put $B=U^G$. By Theorem~\ref{thm:regularity}
and \cite[Corollary~5.25]{CarnahanMiyamoto2018}, $B$ is simple,
regular and self-contragredient since $G$ is finite abelian.
It is of CFT type and has conformal vector $e$.
The twist restricts trivially to $B$ and $\varphi(h)$ has finite
order and commutes with $B$. By \eqref{eq:temporal-implementer}
and \eqref{eq:global-minimum-constants}, its eigenspaces
$\mathcal H^{(\zeta)}$ in $\mathcal H$ are ordinary $B$-modules.
They have finite length, since regularity gives complete reducibility,
there are finitely many simple types and the weight spaces are finite.
Hence
$$
 Z_{\nu,\sigma}(\tau)
   =\sum_{\zeta^{|\sigma|}=1}\zeta\,
       \Tr_{\mathcal H^{(\zeta)}}q^{L_B(0)-c_U/24}.
$$
The congruence theorem \cite[Theorem~I]{DongLinNg2015} makes these
characters invariant on a common $\Gamma(N)$. Zhu's theorem
\cite{Zhu1996} gives holomorphy on $\HH$ and expresses their modular
transforms as finite linear combinations of characters with finite
principal parts.

Finally, write $\lambda=a/b$ in lowest terms and $D_0=\diag(a,b)$.
Then $D_0\Gamma(Nab)D_0^{-1}\subseteq\Gamma(N)$, giving invariance
of \eqref{eq:all-parameter-match} on $\Gamma(Nab)$. For each
$\gamma\in\mathrm{SL}_2(\Z)$ take $\gamma'\in\mathrm{SL}_2(\Z)$
with $\gamma'\infty=D_0\gamma\infty$. The upper triangular matrix
$(\gamma')^{-1}D_0\gamma$ acts by $\tau\mapsto u\tau+v$ with
$u\in\Q_{>0}$, $v\in\Q$. This substitution preserves the finiteness
of the principal part after clearing denominators. It follows that
$F_{X,Y}$ is meromorphic at every cusp and holomorphic on $\HH$.
\end{proof}

\section{The parafermion family}\label{sec:ade-a-parafermion}

\subsection{Identification with parafermions}

Let $X$ be a connected simply-laced Dynkin diagram, let
$\mathfrak g=\mathfrak g_X$ be the corresponding simple Lie algebra, and
write $Q,P,r,h,\rho$ for its root lattice, weight lattice, rank, dual
Coxeter number, and Weyl vector.  Fix $n\geq2$ and put
$Y=A_{n-1}$. Write $U_{X,n}=U_{X,A_{n-1}}$. The parafermion VOA
is the commutant of the Heisenberg VOA $H_{\mathfrak g}$ in
$L_{\mathfrak g}(n,0)$ \cite{DongRen2017},
$$
 K(\mathfrak g,n)=\operatorname{Com}_{L_{\mathfrak g}(n,0)}H_{\mathfrak g},
$$
where $H_{\mathfrak g}$ has rank $r$ and is generated by the Cartan
subalgebra. Dong and Wang reduced the $C_2$-cofiniteness problem to
rank one \cite{DongWang2011}.  Arakawa, Lam and Yamada established
$C_2$-cofiniteness at every positive integral level \cite{ALY2014},
and Dong and Ren proved rationality \cite[Theorem~5.1]{DongRen2017}.
For $\Lambda$ a dominant integral weight of level at most $n$,
write the affine Heisenberg decomposition as
\begin{equation}\label{eq:para-branching}
 L_{\mathfrak g}(n,\Lambda)=
 \bigoplus_{\lambda\in\Lambda+Q}
   F_{\lambda/\sqrt n}\otimes M^{\Lambda,\lambda},
\end{equation}
where $F_{\lambda/\sqrt n}$ is the Fock module of the indicated momentum
\cite[Section~4]{DongRen2017}.
We use the isomorphism $Q/nQ\xrightarrow{\sim}\mathcal D_0$,
$[\lambda]\mapsto[\lambda\otimes\varpi_1]$, where $[\varpi_1]$
generates $P_Y/Q_Y$.

\begin{theorem}\label{thm:ade-a-parafermion}
For every simply laced $X$ and $n\ge2$,
$$
 U_{X,n}\cong K(\mathfrak g,n),\qquad
 H_{[\lambda]}\cong M^{0,\lambda}\quad(\lambda\in Q).
$$
The central charge is
$c_{X,n}=n\dim(\mathfrak g)/(n+h)-r=hr(n-1)/(n+h)$.
\end{theorem}

\begin{proof}
Realize $Q_Y$ as the sum-zero sublattice of $\Z^n$, with
$\varpi_1=\mathbf e_1-\frac1n\sum_i\mathbf e_i$. Under
$q\otimes(m_i)\mapsto(m_iq)$, $L$ becomes the sum-zero lattice in
$Q^{\oplus n}$. The tensor product cocycle restricts to
\eqref{eq:main-cocycle}, by taking the same $\mathsf B_X$ in each
factor. In $W=V_Q^{\otimes n}$ this identifies $V_L$ with
$\Com_W(H)$, where $H$ is the diagonal Cartan Heisenberg VOA.

Let $A=L_{\mathfrak g}(n,0)$ be the diagonal affine subalgebra.
For each $i<j$, write $\omega_{\mathrm{rel},ij}$ for the Heisenberg
conformal vector in the direction $(\mathbf e_i-\mathbf e_j)/\sqrt2$.
Expanding the diagonal Sugawara state as in
\eqref{eq:relative-sugawara-state} gives
$$
 (n+h)(\omega_W-\omega_A)
   =2\sum_{i<j}\omega_{\mathrm{rel},ij}+E
   =n\omega_L+E .
$$
Indeed the mixed root terms are the exponentials of
$\alpha\otimes(\mathbf e_i-\mathbf e_j)$ for all roots $\alpha$
of $X$, with the sign in \eqref{eq:diagonal-relative-coset-state}.
The matrix $\sum_{i<j}(\mathbf e_i-\mathbf e_j)
(\mathbf e_i-\mathbf e_j)^t$ acts by $n$ on the sum-zero space.
Since $h_Y=n$, it follows that $f=\omega_W-\omega_A$ and
$e=\omega_A-\omega_H$. Lemma~\ref{lem:affine-cartan-minimum}
with $\nu=\id$ gives $\ker_W f_1=A$. Taking the commutant of
$H$ identifies $U_{X,n}$ with $K(\mathfrak g,n)$ and gives its
central charge. Since $f\in\Com_W A$, it also follows that
$\Com_W(\Com_W A)=A$.

More generally, at total charge $\lambda\in Q$ the diagonal
Heisenberg highest space of $W$ has only relative oscillators and
relative momenta
$$
 (x_i-\lambda/n)_{i=1}^n,\qquad x_i\in Q,\quad\sum_i x_i=\lambda .
$$
These form $L+\lambda\otimes\varpi_1$, as one sees by taking
$x_1=\lambda$ and the other $x_i=0$. For $(y_i)\in L$, the identity
$\sum_i y_i^t\mathsf B_X x_i=\sum_i y_i^t\mathsf B_X(x_i-\lambda/n)$
in simple-root coordinates follows from $\sum_i y_i=0$. The action
therefore agrees with \eqref{eq:ordinary-module-gauge}. Intersecting this
$V_L$-module with $\ker_W f_1=A$ gives
$M^{0,\lambda}$ by \eqref{eq:para-branching}.
\end{proof}

\subsection{Modules of the auxiliary extension}
\label{subsec:ade-a-extension}

Let $P_+^n$ denote the dominant integral weights of level at most $n$.
By \cite[Section~4]{DongRen2017} and
\cite[Theorems~5.1--5.2]{AiDongJiaoRen2018}, the irreducible
$K(\mathfrak g,n)$-modules are the $M^{\Lambda,\lambda}$ with
$\Lambda\in P_+^n$ and $\lambda\in(\Lambda+Q)/nQ$, up to the free
$P/Q$-action by field identification. There are $|P_+^n|n^r/|P/Q|$
such modules up to isomorphism, and fusion with $M^{0,\delta}$
adds $\delta\in Q/nQ$ to the charge $\lambda$. For the modular
transformations of their trace functions, see
\cite[Theorems~6.1--6.2]{DongKacRen2019}.

\begin{corollary}\label{cor:ade-a-extension}
Let $D=Q/nQ$ and let $\gamma=\gamma_X:D\hookrightarrow D_J=J^*/J$
be the map in \eqref{eq:completion-graph}. For $\eta\in D_J$, the
$K(\mathfrak g,n)\otimes V_J$-module $M^{\Lambda,\lambda}\otimes V_{J+\eta}$
induces an ordinary $\widetilde U$-module if and only if
\begin{equation}\label{eq:ade-a-locality}
 -\frac{\ip{\delta}{\lambda}}{n}+\ip{\gamma(\delta)}{\eta}_J
 \equiv 0\pmod{\Z}\qquad(\delta\in D).
\end{equation}
The number of inequivalent irreducible ordinary $\widetilde U$-modules is
$$
 \#\operatorname{Irr}(\widetilde U)
 =|P_+^n|\,|P/Q|^{n-2}(2n-1)^{r(n-1)}.
$$
\end{corollary}
\begin{proof}
By \eqref{eq:enriched-branching} and Theorem~\ref{thm:ade-a-parafermion},
the summands of $\widetilde U$ are
$M^{0,\delta}\otimes V_{J+\gamma(\delta)}$ for $\delta\in D$.
By the fusion rule above, $M^{0,-\delta}$ is the fusion inverse of
$M^{0,\delta}$. By the lattice fusion law the summands therefore
form a group of simple currents indexed by $D$.
By \eqref{eq:para-branching}, the charge term in the parafermion
conformal weight is $-\norm{\lambda}^2/(2n)$ modulo $\Z$.
The balancing identity therefore gives the left side of
\eqref{eq:ade-a-locality} as the double braiding exponent. Locality is
equivalent to its vanishing modulo $\Z$ for every $\delta\in D$
\cite[Theorem~3.4]{HKL2015},
\cite[(3.7)--(3.8) and Theorem~3.7]{YamadaYamauchi2021}.
Fusion translates $(\lambda,\eta)$ by $(\delta,\gamma(\delta))$,
so injectivity of $\gamma$ makes the action on irreducible tensor
product modules free. By \cite[Theorem~3.7 and Corollary~3.10]{YamadaYamauchi2021},
the $D$-orbits satisfying the locality condition \eqref{eq:ade-a-locality}
parametrize the irreducible ordinary $\widetilde U$-modules.
Since the discriminant pairing on $D_J$ is perfect and $\gamma$ is
injective, every character of $D$ is induced by exactly $|D_J|/|D|$
elements of $D_J$. Thus for each irreducible parafermion module
there are $|D_J|/|D|$ choices of $\eta$ satisfying
\eqref{eq:ade-a-locality}. Each orbit has size $|D|$. Hence
$$
 \#\operatorname{Irr}(\widetilde U)
 =\frac{|D_J|}{|D|^2}\,\#\operatorname{Irr}(K(\mathfrak g,n)).
$$
Then $|D|=n^r$ and \eqref{eq:graph-lattice} gives
$|D_J|=(2n-1)^{r(n-1)}|P/Q|^{n-1}n^r$.
\end{proof}

\bigskip
\noindent
\textbf{Acknowledgements}.
H. W. was supported by the National Key R$\&$D Program of China (Grant No. 2024YFA1014500). K. S. is supported by China NSF grant No.~1250010384.

\bigskip
\noindent
\textbf{Declaration of AI Use.} 
The main goal of this paper is to prove Conjecture~1.1 of our earlier paper \cite{SunWang2026}. We began with the idea of realizing generalized Nahm sums associated with pairs of Dynkin diagrams as twisted traces on modules for suitable vertex operator algebras. Guided by this idea, we worked interactively with OpenAI Codex to explore the notion of Nahm VOA and to develop and refine parts of the construction and proof. We also used Codex to search the literature and prepare the manuscript. The authors take full responsibility for the mathematical content.

\raggedbottom
\renewcommand{\bibliofont}{\fontsize{9.3}{11.2}\selectfont}

\end{document}